\documentclass[11pt,a4paper]{article}
\usepackage[T1]{fontenc}
\usepackage{lmodern,amsmath,amssymb,amsthm,mathtools,microtype,xcolor}
\usepackage[margin=24mm]{geometry}
\usepackage[colorlinks=true,linkcolor=blue!45!black,citecolor=blue!45!black,urlcolor=blue!45!black]{hyperref}

\newcommand{\Om}{\Omega}
\newcommand{\R}{\mathbb R}
\newcommand{\dv}{\operatorname{div}}
\newcommand{\cu}{\operatorname{curl}}
\newcommand{\av}[1]{\langle #1\rangle}
\newcommand{\LL}{\mathcal L}
\newcommand{\rn}{\bar\rho}
\newcommand{\doi}[1]{\href{https://doi.org/#1}{doi:#1}}

\newtheorem{theorem}{Theorem}[section]
\newtheorem{external}{Theorem}

\newtheorem{lemma}[theorem]{Lemma}
\newtheorem{proposition}[theorem]{Proposition}
\newtheorem{corollary}[theorem]{Corollary}
\theoremstyle{remark}
\newtheorem{remark}[theorem]{Remark}
\newtheorem{example}[theorem]{Example}

\allowdisplaybreaks[1]

\hypersetup{
  pdftitle={Exponential stability of three-dimensional compressible nematic flows in bounded domains},
  pdfauthor={Yao Xiao}
}
\title{Exponential stability of three-dimensional compressible nematic flows in bounded domains}
\author{Yao Xiao\thanks{Corresponding author. Email: \href{mailto:yaoxiao@wbu.edu.cn}{\nolinkurl{yaoxiao@wbu.edu.cn}}.}\\[0.6em]
  \small School of Artificial Intelligence and Big Data, Wuhan Business University\\
  \small 816 Dongfeng Avenue, Wuhan Economic and Technological Development Zone\\
  \small Wuhan, Hubei 430056, PR China}
\date{}
\begin{document}
\maketitle
\begin{abstract}
We study global strong solutions of the compressible nematic liquid crystal equations in a bounded simply connected domain $\Omega\subset\mathbb R^3$, with Navier-slip conditions for the velocity $u$ and homogeneous Neumann conditions for the director $d$.
For a solution of positive total mass, suppose that the density $\rho$ and the director satisfy $\sup_{t\ge0}\|\rho(t)\|_{L^\infty(\Omega)}<\infty$ and $\int_0^\infty\!\int_\Omega|\nabla d|^4\,dx\,dt<\infty$.
Then the relative energy and the $L^2(\Omega)$ norms of $\nabla u$ and $\nabla^2d$ are bounded by $Ce^{-ct}$ for every $t\ge1$, even in the presence of vacuum.
This extends the periodic stability result of Liu, Wu and Zhong (\emph{J. Differential Equations}, 2025).
The density also converges exponentially to its mean along each particle that has positive density at a positive time. If the initial density is bounded away from zero, the solution converges exponentially to a constant equilibrium in Sobolev norms. If in addition the domain and data are smooth and the data are compatible to every order, this convergence holds in spatial H\"older norms of every finite order with a common exponential rate.
\end{abstract}

\section{Introduction}
Let $\Omega\subset\mathbb R^3$ be a bounded simply connected domain with
sufficiently smooth boundary consisting of finitely many connected components.
The unknown fields are the mass density $\rho\ge0$, the velocity $u\in\mathbb R^3$, and the director $d\in\mathbb S^2$, which describes the local molecular orientation. With the elastic and relaxation coefficients normalized to one, the isentropic system is
\begin{equation}\label{eq:model}
\left\{\begin{aligned}
&\rho_t+\dv(\rho u)=0,\\
&\rho\dot u+\nabla P(\rho)=\mu\Delta u+(\mu+\lambda)\nabla\dv u-\nabla d\cdot\Delta d,\\
&d_t+u\cdot\nabla d=\Delta d+|\nabla d|^2d,\\
&|d|=1,
\end{aligned}\right.
\end{equation}
where $D_t=\partial_t+u\cdot\nabla$ is the material derivative, $\dot u=D_tu$, $(\nabla d\cdot\Delta d)_i=\partial_i d\cdot\Delta d$, $P(\rho)=a\rho^\gamma$,
$a>0$, $\gamma>1$, $\mu>0$, and $2\mu+3\lambda\geq0$.
The initial and boundary conditions are
\begin{equation}\label{eq:ic}
(\rho,\rho u,d)|_{t=0}=(\rho_0,\rho_0u_0,d_0),
\end{equation}
and
\begin{equation}\label{eq:bc}
u\cdot n=0,\qquad \cu u\times n=0,\qquad
\partial_n d=0\quad\text{on }\partial\Omega.
\end{equation}

Here $n$ is the outward unit normal. We write $\av f=|\Omega|^{-1}\int_\Omega f\,dx$ for the spatial average and $\bar\rho=\av{\rho_0}>0$ for the mean density. Unless a domain is indicated, $\|\cdot\|_r$ denotes the $L^r(\Omega)$ norm. The first velocity condition conserves mass, and the second sets the tangential vorticity to zero. We use the term Navier-slip for this pair of conditions, as in~\cite{HWW,JNS,LZ}. The director satisfies homogeneous Neumann data. In particular, the wall admits every constant orientation.

For a constant director, \eqref{eq:model} reduces to the barotropic compressible Navier--Stokes equations. We refrain ourselves from attempting to introduce the huge literature on this system but mentioning a few most related results. Lions~\cite{Lions} and Feireisl, Novotn\'y and Petzeltov\'a~\cite{FNP} developed the finite-energy weak-solution theory allowing vacuum. For strong solutions, classical results include small perturbations of a positive state in the Cauchy problem for heat-conducting gases~\cite{MN} and small-energy isentropic flows with vacuum in $\mathbb R^3$~\cite{HLX} or a vessel with slip boundaries~\cite{CL}. Liu, Wu and Zhong~\cite{JNS} proved exponential stability of global strong solutions in the same vessel under a uniform upper density bound. Decay for the Cauchy problem has been studied with vacuum~\cite{LX19,WZ} and for large regular solutions with algebraic rates~\cite{HHW,GWY}. Related results include exponential decay in a rigid vessel~\cite{Pad} and in the periodic case with vacuum~\cite{WYZ}, as well as convergence to a nonconstant limiting density under an external potential~\cite{XZ}.

The energy law for nematics dissipates the director tension $\Delta d+|\nabla d|^2d$. At positive times $d\in H^2(\Omega;\mathbb S^2)$, and the Sobolev product rule gives $d\cdot\Delta d=-|\nabla d|^2$ in distributions. Both sides lie in $L^2$. Thus the normal component of $\Delta d$ is $-|\nabla d|^2d$ almost everywhere, and the tension is its tangential component. Orthogonality gives
\begin{equation}\label{eq:tension-split}
 |\Delta d|^2=|\Delta d+|\nabla d|^2d|^2+|\nabla d|^4 \qquad\text{a.e. in }\Omega .
\end{equation}
The boundary condition enters the energy law through $\int_{\partial\Omega}\partial_n d\cdot d_t\,dS=0$. In resistive magnetohydrodynamics, magnetic dissipation controls the gradient of the magnetic field under the boundary conditions of~\cite[Lemmas 2.4 and 3.1]{LWZMHD}. For the director, the quartic term in \eqref{eq:tension-split} can persist even when the tension vanishes.

On the fixed spatial interval $[0,1]$, Ding, Lin, Wang and Wen~\cite[Theorem~1.2, p.~541]{DLWW} proved global existence and uniqueness of strong solutions with possible initial vacuum, without a small-energy assumption. Mei~\cite{MeiFree} treated a moving liquid--vacuum interface for non-isothermal flow, and Li, Wang and Shi~\cite{LWS} considered degenerate viscosity at the free boundary. For incompressible nematics, J.~Li~\cite{LiNLC} allowed vacuum in a bounded domain under a smallness condition in three dimensions, while Hong and Mei~\cite{HongMei} used uniformly local $L^3$ bounds to obtain local solutions in $\mathbb R^3$.

In three dimensions, Lin, Lai and Wang~\cite{LLW} constructed global finite-energy weak solutions of the compressible nematic system under a hemisphere condition with prescribed director data on the wall. Huang, Wang and Wen proved local existence and uniqueness of strong solutions for compatible data allowing vacuum under the boundary conditions \eqref{eq:bc}~\cite[(1.9), p.~2224, and Theorem~1.2, p.~2225]{HWW}. Small initial energy gives global classical solutions in the whole space by Li, Xu and Zhang~\cite{LXZNLC}, and unique global strong solutions in the vessel with \eqref{eq:bc} by Liu and Zhong~\cite[Theorem~1.1]{LZ}.

Earlier stability results for compressible nematics include symmetric flows with positive density~\cite{TY} and large regular solutions in the whole space~\cite{CHXY}. Liu, Wu and Zhong~\cite[Theorem~1.1]{LWZ} proved exponential stability for periodic compressible nematic flow on $\mathbb T^3$ for initial data satisfying their condition (1.10), under the bounds
\[
 \sup_{t\ge0}\|\rho(t)\|_{L^\infty(\mathbb T^3)}<\infty,\qquad
 \int_0^\infty\|\nabla d(t)\|_{L^\infty(\mathbb T^3)}^2\,dt<\infty .
\]
Their limiting velocity is determined by the conserved momentum. In Remark~1.4 they suggested adapting their method to bounded domains with slip and Neumann boundary conditions. Here the wall and simple connectivity force a velocity of zero divergence and curl with zero normal trace to vanish. The remaining question is when the director relaxes to a constant.

Theorem~\ref{thm:first} gives exponential decay of the relative energy and the $L^2$ norms of $\nabla u$ and $\nabla^2d$ for every $t\ge1$, provided the density is uniformly bounded and $\nabla d$ has finite space--time $L^4$ norm on $\Omega\times(0,\infty)$. The energy law and \eqref{eq:tension-split} give $\int_0^\infty\|\Delta d\|_2^2\,dt<\infty$. To estimate the density fluctuation, we test the momentum equation against $\nabla\psi$, where $\Delta\psi=\rho-\bar\rho$, $\partial_n\psi=0$ and $\av\psi=0$. The pressure controls $\|\rho-\bar\rho\|_2^2$, as in the Bogovskii test for weak solutions~\cite{FZZ,PSW}. Together with viscous dissipation, these estimates yield a time at which the relative energy and $\|\nabla u\|_2^2+\|\Delta d\|_2^2$ are small enough to apply the continuation theorem of Liu and Zhong~\cite{LZ}.

Corollary~\ref{cor:transport} gives exponential convergence to $\bar\rho$ along particles carrying positive density at a positive time. An initial vacuum point persists if $\int_0^T\|\nabla u\|_\infty\,dt<\infty$ for every finite $T$. In that case $\|\nabla\rho(t)\|_r$ has an exponential lower bound for $3<r\le q$, where $q$ is the density exponent in the strong-solution class. When $\inf_{\bar\Omega}\rho_0>0$, Theorem~\ref{thm:second}(1) gives exponential convergence of $(\rho,u,d)$ to $(\bar\rho,0,d_\infty)$ in $W^{1,q}\times W^{1,6}\times H^3$ for a constant unit director $d_\infty$. If the domain and data are also smooth and the data are compatible to every order, a pressure correction preserving the slip conditions yields spatial H\"older convergence at a common rate for all finite orders in Theorem~\ref{thm:second}(2).

\section{Main results}\label{sec:main}
We first give a decay criterion for a global strong solution that may contain vacuum. Its consequences along particle paths explain the role of a positive lower density bound in the higher-order theorem.

The relative energy measured from the constant state of density $\bar\rho$ is
\[
 \int_\Omega\left(\tfrac12\rho|u|^2+\tfrac12|\nabla d|^2+G(\rho)\right)dx,
 \qquad
 G(\rho)=\rho\int_{\bar\rho}^{\rho}\frac{P(s)-P(\bar\rho)}{s^2}\,ds .
\]
Here $G(0)=P(\bar\rho)$ by continuous extension. The initial relative energy is this integral evaluated on $(\rho_0,u_0,d_0)$. Spatial H\"older norms are taken on $\bar\Omega$. We write $[g]_\theta=\sup_{x\ne y}|g(x)-g(y)|/|x-y|^\theta$ for the spatial seminorm, with $x,y\in\bar\Omega$ and $0<\theta<1$.

\paragraph{Solution class.} We consider a strong solution of finite initial energy to \eqref{eq:model}--\eqref{eq:bc} with its prescribed initial traces, $|d|=1$ and $\rn>0$. The initial traces and positive-time regularity are those in~\cite[Theorem~1.1, (9), (12)]{LZ}. In particular $u_0,d_0$ belong to the slip $H^1$ and Neumann $H^2$ data classes of that theorem. For some $3<q<6$ and every $0<\tau<T$ in the interval of existence,
\begin{align*}
 & (\rho,P(\rho))\in C([0,T];W^{1,q}),\qquad
 \nabla u\in C([\tau,T];H^1)\cap L^2(\tau,T;W^{2,q}),\\
 &u_t\in L^2(\tau,T;H^1),\qquad \sqrt\rho\,u_t\in L^\infty(\tau,T;L^2),\\
 &\nabla d\in C([\tau,T];H^2)\cap L^2(\tau,T;H^3),\qquad
 d_t\in C([0,T];L^2)\cap L^2(\tau,T;H^2).
\end{align*}

For these solutions the relative energy decreases at the rate
\[
 (2\mu+\lambda)\|\dv u\|_2^2+\mu\|\cu u\|_2^2
       +\|\Delta d+|\nabla d|^2d\|_2^2 .
\]
Indeed, testing the momentum equation with $u$ gives the work $-\int_\Omega(u\cdot\nabla d)\cdot\Delta d$, which cancels the corresponding term in the derivative of $\frac12\|\nabla d\|_2^2$. The identity $\rho G'(\rho)-G(\rho)=P(\rho)-P(\bar\rho)$ accounts for the pressure work, and all boundary terms vanish by \eqref{eq:bc}. Lemma~\ref{lem:energy} gives the full balance, including the boundary integrals. The density and the director enter the criterion through different estimates. An upper bound on $\rho$ controls the convection term in the pressure estimate. For the director, \eqref{eq:tension-split} shows that the energy law controls the squared tension and leaves the term $|\nabla d|^4$ to be estimated.

\begin{theorem}[Exponential stability with possible vacuum]\label{thm:first}
Let $(\rho,u,d)$ be a global strong solution in the class above. Assume that
\begin{equation}\label{ass:global}
 \sup_{t\ge0}\|\rho(t)\|_\infty<\infty,\qquad
 \int_0^\infty\|\nabla d(t)\|_4^4\,dt<\infty .
\end{equation}
Set $M=\sup_{t\ge0}\|\rho(t)\|_\infty$. There exists $\eta_0>0$, depending only on $M,\bar\rho,\Omega$ and the physical parameters, such that the relative energy at time $t$ is bounded by $Ce^{-\eta_0t}$ for $t\ge1$. With the same $\eta_0$,
\begin{equation}\label{eq:goal}
 \|\rho(t)-\rn\|_2^2+\|\sqrt\rho\,u(t)\|_2^2+\|\nabla u(t)\|_2^2+
 \|\nabla d(t)\|_2^2+\|\nabla^2d(t)\|_2^2\le Ce^{-\eta_0 t/2},\qquad t\ge1 .
\end{equation}
The prefactor $C$ may depend on the solution.
\end{theorem}

\begin{remark}\label{rem:fluid-decay}
For the compressible Navier--Stokes equations with the slip conditions in \eqref{eq:bc}, Liu, Wu and Zhong~\cite[Theorem~1.1, (1.7)--(1.9)]{JNS} proved that the density bound in \eqref{ass:global} gives exponential $L^2$ decay of $\rho-\bar\rho$, $\sqrt\rho\,u$, $\nabla u$ and $\sqrt\rho\,\dot u$ for global strong solutions in their data class. For Lions--Feireisl weak solutions with no-slip data and $\gamma>3/2$, Peng, Shi and Wu~\cite{PSW} obtained exponential decay of the relative energy.
\end{remark}

\begin{remark}\label{rem:heat-flow-decay}
For a global finite-energy harmonic map heat flow $d_t=\Delta d+|\nabla d|^2d$ into $\mathbb S^2$ with $\partial_n d=0$ and the director regularity stated above for positive times, the quartic bound in \eqref{ass:global} gives $\|d(t)-d_\infty\|_{H^2}\le Ce^{-c_\Omega t}$ for $t\ge1$ and some constant $d_\infty\in\mathbb S^2$. Indeed, $\int_1^\infty\|\Delta d\|_2^2\,dt<\infty$ by \eqref{eq:tension-split} and the energy bound $\int_1^\infty\|d_t\|_2^2\,dt\le\tfrac12\|\nabla d(1)\|_2^2$. For any $\delta>0$ we can thus choose $s\ge1$ with $\|\Delta d(s)\|_2<\delta$. Put $m=\av{d(s)}$. Neumann regularity and $|d|=1$ give
\[
 \|d(s)-m\|_{H^2}\le C_\Omega\delta,\qquad
 1-|m|^2=|\Omega|^{-1}\|d(s)-m\|_2^2 .
\]
For small $\delta$, $m\ne0$ and $\|d(s)-e\|_{H^2}\le C_\Omega(\delta+\delta^2)$ with $e=m/|m|$.
Rotate coordinates so that $e=(0,0,1)$ and write $d=(v,\sqrt{1-|v|^2})$ near $e$. The two components of $v$ satisfy homogeneous Neumann conditions and
\[
 v_t-\Delta v=v\sum_{i=1}^3\left(|\partial_i v|^2+
                \frac{(v\cdot\partial_i v)^2}{1-|v|^2}\right).
\]
Replacing one $\partial_i v$ in each product by $\partial_i w$ gives a linear map of $w$ from $H^3$ to $H^1$ that depends smoothly on $v\in H^2$, since $H^2\cdot H^1\subset H^1$ in three dimensions. For the Neumann Laplacian on $H^1$, the spectral theorem gives maximal $L^2$ regularity and the initial trace space $\{w\in H^2:\partial_n w=0\}$. Integration of $-\Delta(d\cdot e)=|\nabla d|^2(d\cdot e)$ shows that all nearby equilibria are constants. The tangent space to these constants is the semisimple kernel of $-\Delta$, and the first positive Neumann eigenvalue separates it from the remaining spectrum. By rotational invariance the stability neighborhood and rate at a constant map can be chosen independently of $e$. Taking $\delta$ small enough, the normal stability theorem of Pr\"uss, Simonett and Zacher~\cite[Theorem~2.1, p.~3905]{PrSZ} gives exponential $H^2$ convergence from time $s$. Regularity on $[1,s]$ extends the bound to $t\ge1$.
\end{remark}

\begin{remark}\label{rem:initial-hemisphere}
Suppose the Neumann initial map $d_0\in H^2(\Omega;\mathbb S^2)$ satisfies $d_0\cdot e\ge\kappa>0$ on $\bar\Omega$ for some fixed $e\in\mathbb S^2$. For the pure heat flow assume the prescribed $L^2$ initial trace and the Dirichlet energy inequality from time zero. For both flows $h=d\cdot e$ satisfies $(\partial_t+u\cdot\nabla-\Delta)h=|\nabla d|^2h$ with $\partial_n h=0$, taking $u=0$ for the pure heat flow. Both solutions attain $d_0$ uniformly (Appendix~\ref{app:hemisphere}). For $0<\varepsilon<\kappa$ and all small $\delta>0$, the subsolution $\kappa-\varepsilon$ lies below $h(\delta)$. Comparison on $[\delta,T]$, where the coefficients are bounded, followed by $\delta\downarrow0$ and $\varepsilon\downarrow0$, gives $h\ge\kappa$ for all time. Lemma~\ref{lem:hemisphere} and the energy law give
\[
 \int_0^\infty\|\nabla d\|_4^4\,dt
 \le C_{\Omega,\kappa}\int_0^\infty\|\Delta d+|\nabla d|^2d\|_2^2\,dt<\infty .
\]
Thus Remark~\ref{rem:heat-flow-decay} applies to the pure heat flow. For the coupled system, the density bound in \eqref{ass:global} then suffices for Theorem~\ref{thm:first}, including \eqref{eq:goal}.
\end{remark}

\begin{remark}\label{rem:shell}
On the shell $\Omega=\{a_0<|x|<b_0\}$ with $0<a_0<b_0$, the harmonic map $d(x)=x/|x|$ has $\partial_n d=0$ and $\Delta d=-|\nabla d|^2d$. Its tension and elastic force vanish, so $(\bar\rho,0,d)$ is stationary with elastic energy $4\pi(b_0-a_0)>0$. Here $\|\nabla d(t)\|_4$ is a positive constant, so $\int_0^\infty\|\nabla d(t)\|_4^4\,dt=\infty$.
\end{remark}

Liu, Wu and Zhong assume the same uniform density bound in their periodic theorem~\cite[Theorem~1.1, (1.11), p.~112]{LWZ}. To compare the director hypotheses, take all spatial norms on the same domain. Then
\[
 \int_0^\infty\|\nabla d(t)\|_4^4\,dt
 \le \left(\sup_{t\ge0}\|\nabla d(t)\|_2^2\right)
     \int_0^\infty\|\nabla d(t)\|_\infty^2\,dt .
\]
The energy balance above bounds the first factor by twice the initial relative energy. Their assumption $\nabla d\in L^2(0,\infty;L^\infty)$ makes the second factor finite. Hence, on a finite-energy solution, their director hypothesis implies the space--time $L^4$ condition in \eqref{ass:global}.

There is also a sufficient condition stated entirely in terms of uniform spatial bounds. Keep the density bound in \eqref{ass:global} and assume
\[
 \sup_{t>0}\|\nabla d(t)\|_3\le (2C_{\mathrm{Neumann}})^{-1},
\]
where $C_{\mathrm{Neumann}}$ depends only on the domain and satisfies $\|\nabla d\|_6\le C_{\mathrm{Neumann}}\|\Delta d\|_2$ for Neumann data. Then $\|\nabla d\|_4^2\le\|\nabla d\|_3\|\nabla d\|_6\le\tfrac12\|\Delta d\|_2$. Squaring and using \eqref{eq:tension-split} gives $3\|\nabla d\|_4^4\le\|\Delta d+|\nabla d|^2d\|_2^2$. Integration of the energy balance now gives the integral bound in \eqref{ass:global}. A sufficiently small uniform $L^4$ bound also suffices, since $\|\nabla d\|_3\le|\Omega|^{1/12}\|\nabla d\|_4$.

The following two consequences of Theorem~\ref{thm:first} concern density along particle paths and convergence at positive density.

Estimate \eqref{eq:goal} controls the density in $L^2$. The continuity equation distinguishes particles carrying positive density from those starting in vacuum. Let $X(t;\tau,x)$ denote the position at time $t$ of the particle at $x$ at time $\tau$, so that $\partial_t X(t;\tau,x)=u(t,X(t;\tau,x))$ and $X(\tau;\tau,x)=x$.

\begin{corollary}[Density along particle paths]\label{cor:transport}
Let $(\rho,u,d)$ satisfy the hypotheses of Theorem~\ref{thm:first}.
\begin{enumerate}
\item There is a rate $c>0$ such that for each $\tau>0$ there is $C_\tau>0$ with the following property. For every $m>0$ and $x\in\bar\Omega$ with $\rho(\tau,x)\ge m$,

\begin{equation}\label{eq:particle-density}
 \big|\rho(t,X(t;\tau,x))-\bar\rho\big|
 \le C_\tau\big[1+(\bar\rho/m)^\gamma\big]e^{-c(t-\tau)},\qquad t\ge\tau .
\end{equation}

The rate is independent of $\tau,m$, and $C_\tau$ is independent of $m$. Vacuum is allowed elsewhere.
\item If $\rho_0(x_0)=0$ for some $x_0\in\bar\Omega$ and $\int_0^T\|\nabla u\|_\infty\,dt<\infty$ for every finite $T$, then $\min_{\bar\Omega}\rho(t)=0$ at every finite time. With the energy exponent $\eta_0$ of Theorem~\ref{thm:first},

\[
 \|\nabla\rho(t)\|_r\ge c_r\exp\!\{\eta_0(1/3-1/r)t\},
 \qquad 3<r\le q,\quad t\ge1 .
\]
\end{enumerate}
\end{corollary}

If the initial density is strictly positive, continuity gives a common lower bound at a small positive time. Part (1) of Corollary~\ref{cor:transport} then applies to every particle and yields uniform density relaxation. This supplies the positive coefficients needed to estimate derivatives of the coupled equations.

\begin{theorem}[Exponential stability at positive density]\label{thm:second}
Let $(\rho,u,d)$ be a global strong solution in the class above. Assume $\inf_{\bar\Omega}\rho_0>0$ and \eqref{ass:global}.
\begin{enumerate}
\item There exist $c_*,C,c>0$ and $d_\infty\in\mathbb S^2$ such that $\rho\ge c_*$ for all time and
\[
 \|\rho(t)-\bar\rho\|_{W^{1,q}}+\|u(t)\|_{W^{1,6}}+\|d(t)-d_\infty\|_{H^3}
 \le Ce^{-ct},\qquad t\ge1 .
\]
\item If the domain and initial data are smooth and the data are compatible to every order, then there is $\eta_*>0$ such that for each integer $k\ge0$ and $0<\alpha<1$,

\begin{equation}\label{target}
 \|\rho(t)-\rn\|_{C^{k,\alpha}}+\|u(t)\|_{C^{k,\alpha}}+
 \|d(t)-d_\infty\|_{C^{k+1,\alpha}}\le C_{k,\alpha}e^{-\eta_*t}
 \qquad(t\ge0).
\end{equation}

The prefactor may depend on the data and the order. The exponent is common to all $k,\alpha$.
\end{enumerate}
\end{theorem}

Part (1) supplies the starting estimate for the derivative induction in part (2). The proof of part (2) obtains a common exponent by interpolating a uniform higher-order bound with decay in the supremum norm. The formal time derivatives $u_j^0,d_j^0$ are computed recursively from the prescribed data by the equations. Proposition~\ref{prop:compact} identifies them with the time traces of the solution. Compatibility in part (2) means $u_j^0\cdot n=0$, $(\cu u_j^0)\times n=0$ and $\partial_n d_j^0=0$ on $\partial\Omega$ for every $j\ge0$. Data equal to $(\bar\rho,0,e)$ near the wall, with $e\in\mathbb S^2$, satisfy these conditions at every order.

\begin{example}[Initial data with a vacuum region]\label{rem:examples}
Fix $\bar\rho>0$. Choose smooth compactly supported functions $v:\Omega\to\R^3$ and $\varphi:\Omega\to\R$ with $\nabla\varphi\not\equiv0$. Take $x_*\in\Omega$ and $0<2\ell<\operatorname{dist}(x_*,\partial\Omega)$. Choose a smooth cutoff $0\le\chi_\ell\le1$ that is one for $|x-x_*|\le\ell$ and zero for $|x-x_*|\ge2\ell$. Set
\[
 \rho_0=\bar\rho\,\frac{1-\chi_\ell}{1-\langle\chi_\ell\rangle},\quad
 u_0=\varepsilon v,\quad
 d_0=(\sin(\varepsilon \varphi),0,\cos(\varepsilon \varphi)).
\]

The mean density is $\bar\rho$ and $\rho_0=0$ on $|x-x_*|\le\ell$. Since $\av{\chi_\ell}=O(\ell^3)$, we have $\rho_0\le2\bar\rho$ for small $\ell$ and $|\rho_0-\bar\rho|\le C\ell^3$ outside $|x-x_*|<2\ell$. Splitting the internal energy over these two regions gives
\[
 \int_\Omega G(\rho_0)\,dx\le C(\ell^3+\ell^6),\qquad
 \|\nabla u_0\|_2^2+\|\Delta d_0\|_2^2\le C\varepsilon^2
 \quad(0<\varepsilon\le1).
\]
The kinetic and elastic energies are also $O(\varepsilon^2)$. Take $\widehat\rho=\max\{2\bar\rho,\bar\rho+1\}$ and fix both squared derivative bounds at one. For sufficiently small $\ell,\varepsilon$, Liu and Zhong~\cite[Theorem~1.1]{LZ} give a global strong solution with $\rho\le2\widehat\rho$. Their energy threshold is independent of $\|\nabla\rho_0\|_q$. Taking $\varepsilon\|\varphi\|_\infty\le\pi/3$ gives $d_0\cdot(0,0,1)=\cos(\varepsilon\varphi)\ge1/2$. Remark~\ref{rem:initial-hemisphere} and the energy law now give the second bound in \eqref{ass:global} directly.
\[
 \int_0^\infty\|\nabla d\|_4^4\,dt
 \le C_{\Omega,1/2}\int_0^\infty\|\Delta d+|\nabla d|^2d\|_2^2\,dt
 \le C(\ell^3+\varepsilon^2).
\]
A stationary solution has zero tension by the energy law, whereas the initial director here has
\[
 \Delta d_0+|\nabla d_0|^2d_0
 =\varepsilon\Delta\varphi\,(\cos(\varepsilon\varphi),0,-\sin(\varepsilon\varphi))\not\equiv0 .
\]
Setting $\chi_\ell=0$ gives positive-density data as well.
\end{example}

\section{Preliminaries}\label{sec:prelim}
Throughout, $\Omega$ is the domain specified in the introduction, with smooth boundary for estimates of arbitrarily high order. We write $\nu=2\mu+\lambda$, $P=P(\rho)$, $p=P(\rho)-P(\bar\rho)$, $\omega=\cu u$ and $F=\nu\dv u-p$. The Lam\'e operator is $\LL=\mu\Delta+(\mu+\lambda)\nabla\dv$. The letters $C,c$ denote positive constants that may vary between estimates. Spatial constants at fixed order may depend on the domain and the exponents. A subscript such as $M$ records additional dependence on the density bound.
The sign $\sim$ between two nonnegative quantities means that each is bounded by a positive constant times the other, uniformly in $x,t$ on the range in question. For a multi-index $\beta$, $D_x^\beta$ denotes the corresponding Cartesian derivative, and $D_x^l$ collects all spatial derivatives of order $l$.
\begin{center}\small
\begin{tabular}{@{}l l@{}}
Symbol & Definition or role\\ \hline
$\av f,\ \rn,\ p$ & spatial mean, conserved mean density, pressure fluctuation\\
$G(\rho)$ & relative internal energy density\\
$\mathsf T(d),\ S_d$ & elastic stress and its divergence\\
$D_u$ & viscous dissipation $\nu\|\dv u\|_2^2+\mu\|\cu u\|_2^2$\\
$e_*,\ \eta_0$ & restart threshold, energy decay exponent\\
$\Phi,\ \mathcal T f$ & density cross term, gradient of the mean-zero Neumann solution for $f-\av f$\\
$\omega,\ F,\ \LL$ & vorticity, effective viscous flux, Lam\'e operator\\
$V,\ z,\ X$ & pressure correction, corrected velocity, particle flow\\
$R_l$ & spatial derivatives $D_x^l\rho$
\end{tabular}
\end{center}

\begin{lemma}[Div--curl recovery and the logarithmic gradient bound]\label{pre:div}
Let $1<b<\infty$, $k=0,1$, and assume $\partial\Omega$ is $C^{k+1,1}$. If $v\in W^{k+1,b}(\Omega;\R^3)$ and $v\cdot n=0$, then
\[
 \|v\|_{W^{k+1,b}}\le C\big(\|\dv v\|_{W^{k,b}}+\|\cu v\|_{W^{k,b}}\big).
\]
For $q>3$ and $v\in W^{2,q}$ on a smooth domain, assume in addition $(\cu v)\times n=0$. Then
\[
 \|\nabla v\|_\infty
 \le C(\|\dv v\|_\infty+\|\cu v\|_\infty)
             \log(e+\|\nabla^2v\|_q)+C\|\nabla v\|_2+C .
\]
\end{lemma}
These are Lemmas 2.4 and 2.8 of~\cite{LZ}. We use the first at $(k,b)=(0,2),(0,6),(1,q)$. The zero normal trace and simple connectivity remove the harmonic kernel. The second estimate requires both slip traces.

\begin{lemma}[Normalized Neumann inverse]\label{pre:neu}
Let $\Delta\psi=f-\av f$, $\partial_n\psi=0$ and $\av\psi=0$, and set $\mathcal T f=\nabla\psi$. For $1<b<\infty$, $k\ge0$ an integer and $0<\theta<1$, the Neumann estimates on a smooth domain read
\[
 \|\psi\|_{W^{k+2,b}}\le C\|f-\av f\|_{W^{k,b}},\qquad
 \|\mathcal T f\|_{C^{k+1,\theta}}\le C\|f-\av f\|_{C^{k,\theta}}.
\]
If $\mathbf g\cdot n=0$, write $\mathcal T\dv \mathbf g=\nabla\phi$, where $\av\phi=0$ and
$\int_\Omega\nabla\phi\cdot\nabla v=\int_\Omega \mathbf g\cdot\nabla v$ for every $v\in H^1$. Then
\[
 \|\mathcal T\dv \mathbf g\|_2\le\|\mathbf g\|_2,\qquad
 \|\mathcal T\dv \mathbf g\|_{C^{k,\theta}}\le C\|\mathbf g\|_{C^{k,\theta}} .
\]
For the $L^2$ estimate the variational definition alone suffices.
\end{lemma}
The scalar estimates follow from Agmon, Douglis and Nirenberg~\cite{ADN}. The mean-zero normalization fixes the additive constant. For the last estimate at $k=0$, apply De Rosa, Latocca and Stefani~\cite[Theorem~A.2]{DLS} with interior datum $-\mathbf g$ and zero normal datum, using their convention $-\Delta\phi=\dv(-\mathbf g)$. We use the weak formulation at this endpoint because $\mathbf g\in C^\theta$ need not have a classical divergence. At $k\ge1$ the scalar estimate applies to $\dv \mathbf g$. In particular, taking $f=\Delta d$ componentwise gives $\|d-\av d\|_{H^{k+2}}\le C\|\Delta d\|_{H^k}$ when $\partial_n d=0$.

\begin{lemma}[Effective flux, vorticity and material derivative]\label{pre:flux}
For strong solutions of \eqref{eq:model} with \eqref{eq:bc}, let $(S_d)_i=\partial_i d\cdot\Delta d$. The estimates needed at exponent six are
\begin{align*}
 \|\dot u\|_6 &\le C(\|\nabla\dot u\|_2+\|\nabla u\|_2^2),\\
 \|\nabla F\|_6+\|\nabla\omega\|_6
 &\le C(\|\rho\dot u\|_6+\||\nabla d||\nabla^2d|\|_6+\|\nabla u\|_2),\\
 \|\nabla u\|_6
 &\le C(\|\rho\dot u\|_2+\||\nabla d||\nabla^2d|\|_2+\|\nabla u\|_2+\|p\|_6).
\end{align*}
\end{lemma}
See~\cite[Lemmas~2.6--2.7, (16), (20), (23), (25)]{LZ}. The flux estimate uses the Neumann data obtained from the momentum equation, namely $\partial_n F=(\rho\dot u+S_d)\cdot n$ in the weak formulation. The term quadratic in $\nabla u$ in the first estimate accounts for the normal component $\dot u\cdot n=-u\cdot(u\cdot\nabla)n$ at the wall.

For the director we apply the boundary Schauder estimate to each component. For the pressure-corrected velocity we need its vector form with slip conditions. In the norms below, one time derivative counts as two spatial derivatives.

\begin{lemma}[Boundary Schauder estimates]\label{lem:wallreg}
Let $\Omega$ be smooth, $J=[s,s+2]$ and $\beta=k+\theta$, with $k$ a nonnegative integer and $0<\theta<1$. Assume $0<a_-\le a_1\le a_+$ and $a_1,b,g\in C^{\beta,\beta/2}(\bar\Omega\times J)$. Consider the equation
\[
 v_t-a_1\Delta v+b\cdot\nabla v=g \quad\text{in }\Omega\times(s,s+2].
\]
For a scalar $v$ impose $\partial_n v=0$. For a vector $v$ impose $v\cdot n=0$ and $(\cu v)\times n=0$. In the vector case the same estimates hold with the Lam\'e operator $\LL$ in place of the componentwise Laplacian.

\smallskip\noindent\emph{Away from the initial time.}
For $0<\delta<2$ put $J_\delta=[s+\delta,s+2]$. Then
\[
 \|v\|_{C^{\beta+2,1+\beta/2}(\bar\Omega\times J_\delta)}
 \le C_\delta\big(\|g\|_{C^{\beta,\beta/2}(\bar\Omega\times J)}
                  +\|v\|_{L^\infty(\bar\Omega\times J)}\big).
\]
\emph{Up to the initial time.}
Assume $v(s)\in C^{k+2,\theta}(\bar\Omega)$. Compute its time derivatives at $s$ from the equation. For a boundary operator of order $r$ in the conditions above, impose that condition on $\partial_t^j v(s)$ whenever $2j+r\le k+2$. The estimate then holds on all of $\bar\Omega\times J$ with the additional term $C\|v(s)\|_{C^{k+2,\theta}(\bar\Omega)}$ on the right.

For fixed $\beta$, the constants depend on the domain, the ellipticity bounds and the indicated norms of $a_1,b$. In the first estimate the constant also depends on $\delta$. Both are independent of the starting time $s$ for uniform coefficient bounds.
\end{lemma}
For the scalar estimate see~\cite[Ch.~IV, \S\S5,10]{LSU}, and for systems with complementing boundary conditions see~\cite{Sol}. We abbreviate the parabolic norm on a time interval by $\|v\|_{\beta;J}=\|v\|_{C^{\beta,\beta/2}(\bar\Omega\times J)}$. The time change $\sigma=2(t-s)/h$ gives both estimates on $[s,s+h]$ for any fixed $h>0$. Constants may depend on $h$ and, in the interior estimate, on the gap at the left endpoint.
\paragraph{Verification of the slip boundary symbol.}
In normal coordinates freeze $a_1$ at a boundary point. A mode $v$ of the principal slip problem satisfies $v_3=0$ and $\partial_3v_i=\partial_i v_3=0$ on the wall for $i=1,2$. Reflect it by
\[
 v(x',-x_3)=S v(x',x_3),\qquad S=\operatorname{diag}(1,1,-1).
\]
The traces of $v$ and $\partial_3v$ match. The Lam\'e operator is invariant under this reflection, so the extension solves the frozen equation in distributions. For a decaying mode with Laplace parameter $\zeta$ and tangential frequency $\xi'$, Fourier transformation in $x_3$ gives, with $\xi=(\xi',\xi_3)$,
\[
 \big[(\zeta+a_1\mu|\xi|^2)I+a_1(\mu+\lambda)\xi\otimes\xi\big]\widehat v=0 .
\]
The eigenvalues $\zeta+a_1\mu|\xi|^2$ and $\zeta+a_1\nu|\xi|^2$ are nonzero for every real $\xi_3$ if $\Re\zeta\ge0$ and $(\zeta,\xi')\ne(0,0)$. Thus $v=0$. The same argument uses the scalar symbol $\zeta+a_1|\xi|^2$ for vector heat flow. Compactness of the wall and uniform positivity of $a_1$ give uniformity in the normalized frequencies. Derivatives of the normal enter only the lower-order boundary terms, which are controlled by interpolation in the local estimates of Lemma~\ref{lem:wallreg}.

A \emph{regular state} at time $s$ means data $(\rho,P(\rho))\in W^{1,q}$, $u\in H^1_\omega$, $d\in H^2_n$ with $|d|=1$, in the initial trace spaces of~\cite{LZ}. Here $H^1_\omega$ denotes their slip data space and $H^2_n$ imposes homogeneous Neumann data. No initial acceleration compatibility is required for this restart. Positive-time strong traces have this regularity. A regular time is one at which the state has these traces.

\begin{external}[Continuation estimates of Liu and Zhong]\label{pre:restart}
Take regular initial traces at time $s$ as above, with $0\le\rho(s)\le\widehat\rho$, $\widehat\rho\ge\bar\rho+1$, and fixed positive upper bounds $K_u,K_d$ on $\|\nabla u(s)\|_2^2,\|\Delta d(s)\|_2^2$. Suppose that
\[
 \int_\Omega\left(\tfrac12\rho|u|^2+\tfrac12|\nabla d|^2+G(\rho)\right)(s,x)\,dx\le\epsilon .
\]
For every sufficiently small upper bound $\epsilon>0$, these data admit a unique global strong continuation with $\rho\le2\widehat\rho$. With $\tau=t-s\ge0$ and $\sigma(\tau)=\min(\tau,1)$,
\begin{align*}
 \sup_{\tau\ge0}\sigma(\tau)\big(\|\nabla u\|_2^2+\|\Delta d\|_2^2\big)(s+\tau)&\le\epsilon^{1/2},\\
 \sup_{\tau\ge0}\sigma(\tau)^2\big(\|\sqrt\rho\dot u\|_2^2+\|\nabla d_t\|_2^2\big)(s+\tau)
 &\le C\epsilon^{1/2},\\
 \int_{s+\tau_1}^{s+\tau_2}\big(\|\nabla\dot u\|_2^2+\|d_{tt}\|_2^2\big)\,dt
 &\le C\epsilon^{1/2}+C\epsilon(\tau_2-\tau_1),\qquad 1\le \tau_1<\tau_2 .
\end{align*}
For a constant $K$ depending on the initial caps there is also a short-time unweighted bound $\sup_{0\le\tau\le1}\big(\|\nabla u\|_2^2+\|\Delta d\|_2^2\big)(s+\tau)\le 3K$ for these solutions. If $\epsilon$ is below the additional absorption threshold $\varepsilon_1$ of~\cite{LZ}, then at positive elapsed times
\begin{equation}\label{eq:LZ-third}
 \|\nabla^3d\|_2^2\le C\big(\|\nabla d_t\|_2^2+\|\nabla d\|_{H^1}^2\big)
 +C\big(\|\nabla u\|_2^2+\|\nabla u\|_2^4\big)\|\nabla^2d\|_2^2 .
\end{equation}
The constants $K,C$ and this additional threshold depend only on the same data bounds as the continuation threshold.
\end{external}
Global continuation follows from Theorem~1.1 of Liu and Zhong~\cite{LZ}. The first weighted bound and the short-time unweighted bound follow from their Proposition~3.1, (33)--(35). Their Lemma~3.6, (84)--(85), gives the other two weighted estimates. The threshold and constants depend only on the two derivative bounds, the upper bound and mean of the density, the domain and the physical parameters. Time translation leaves the equations and boundary conditions unchanged. The first coefficient is one because Proposition~3.1 of~\cite{LZ} improves the bootstrap bound for the weighted energy from $2\epsilon^{1/2}$ to $\epsilon^{1/2}$. The proof fixes the smallness threshold and the lower-order bounds before estimating $\nabla\rho$. The $W^{1,q}$ trace is required for admissibility, but its size does not enter this threshold. We use local uniqueness in~\cite[Lemma 2.1]{LZ} to identify continuations. Estimate~\eqref{eq:LZ-third} follows from (61) of~\cite{LZ} when the initial relative energy is at most $\varepsilon_1$.

\begin{lemma}[Sobolev, Morrey and Poincar\'e estimates on $\Omega$]\label{pre:sob}
In three dimensions the embeddings used below are
\[
 \|f\|_6\le C\|f\|_{H^1},\qquad
 \|f\|_\infty+\|\nabla f\|_6\le C\|f\|_{H^2},\qquad
 \|f\|_{C^{0,1-3/b}(\bar\Omega)}\le C_b\|f\|_{W^{1,b}},\quad 3<b<\infty .
\]
These estimates apply componentwise without trace restrictions. For $1<b<\infty$,
\[
 \|f-\av f\|_b\le C_b\|\nabla f\|_b,\qquad
 \|v\|_b\le C_b\|\nabla v\|_b\quad\text{if }v\cdot n=0 .
\]
In particular, $\|v\|_6\le C\|\nabla v\|_2$ for a tangent $H^1$ field. For a scalar with homogeneous Neumann data the subtraction of the mean is essential in the Poincar\'e estimate.
\end{lemma}
For the embeddings and the mean-zero inequality see~\cite[\S\S5.6, 5.8.1]{Evans}. The tangent-field bound follows directly from Lemma~\ref{pre:div} at $k=0$, since both $\dv v$ and $\cu v$ are bounded in $L^b$ by $C\|\nabla v\|_b$.

\begin{lemma}[Spatial interpolation on the bounded domain]\label{pre:interp}
For $3<b<\infty$, $f\in W^{1,b}$ and $\eta/(1-\eta)=2(1/3-1/b)$, the Gagliardo--Nirenberg estimate is
\[
 \|f\|_\infty\le C_b\|\nabla f\|_b^{1-\eta}\|f\|_2^\eta+C_b\|f\|_2.
\]
On a smooth domain, for each integer $j\ge1$ and $f\in C^{2j}$ we also use
\[
 \|f\|_{C^j}\le C_j\big(\|f\|_\infty^{1/2}\|f\|_{C^{2j}}^{1/2}+\|f\|_\infty\big).
\]
Both estimates hold without boundary conditions. For the quartic director term we also use ordinary Lebesgue interpolation,
$\|\nabla d\|_4^2\le\|\nabla d\|_3\|\nabla d\|_6$, with $\|\nabla d\|_6\le C\|\Delta d\|_2$ when $\partial_n d=0$ by Lemmas~\ref{pre:neu} and~\ref{pre:sob}. For the time differences in Lemma~\ref{potential} we need the following spatial interpolation on a smooth domain. For $L\ge0$ an integer and $0<\theta<1$, put $\epsilon_L=\theta/(L+\theta+3/2)$. Then
\[
 \|f\|_{C^L}\le C_{L,\theta}\|f\|_2^{\epsilon_L}\|f\|_{C^{L,\theta}}^{1-\epsilon_L}.
\]
\end{lemma}
For bounded-domain Gagliardo--Nirenberg inequalities see Li and Zhang~\cite{LiZhang}. To obtain the first estimate at the supremum endpoint, average over $\Omega\cap B_r(x)$, whose volume is at least $c_\Omega r^3$ for $x\in\bar\Omega$ and $0<r\le r_\Omega$. Morrey's inequality applied to $f-\av f$ and Poincar\'e's inequality give
\[
 \|f\|_\infty\le C\big(r^{-3/2}\|f\|_2+r^{1-3/b}\|\nabla f\|_b\big).
\]
Balancing the two terms, with $r$ capped at $r_\Omega$, gives the stated exponent and the extra $C_b\|f\|_2$.

For the other two estimates use the extension of Lu and Yao~\cite[Theorem~26(ii)]{LuYao}, bounded on $L^2$, $C^k$ and $C^{k,\theta}$. For the second estimate take a smooth convolution kernel of integral one with vanishing moments of orders $1$ through $2j-1$. Differentiating the convolution and applying Taylor's formula to the remainder gives, for $0<\delta\le1$,
\[
 \|f\|_{C^j}\le C_j\big(\delta^{-j}\|f\|_\infty+\delta^j\|f\|_{C^{2j}}\big).
\]
For nonzero $f$ choose $\delta=(\|f\|_\infty/\|f\|_{C^{2j}})^{1/(2j)}$. For the last estimate, mollification and the spatial $\theta$-H\"older bound on $D_x^L f$ give
\[
 \|f\|_{C^L}\le C\big(\delta^{-L-3/2}\|f\|_2
                   +\delta^\theta\|f\|_{C^{L,\theta}}\big).
\]
For $0<\|f\|_2\le\|f\|_{C^{L,\theta}}$ take $\delta=(\|f\|_2/\|f\|_{C^{L,\theta}})^{1/(L+\theta+3/2)}$. Balancing the terms gives $\epsilon_L$ as stated. When $\|f\|_2>\|f\|_{C^{L,\theta}}$, the result follows directly from $\|f\|_{C^L}\le\|f\|_{C^{L,\theta}}$.

\begin{lemma}[Gronwall inequality with damping]\label{pre:gron}
Suppose $y\ge0$ is locally absolutely continuous, $a,g\ge0$ are locally integrable and $b\ge0$ is a constant. If $y'+by\le ay+g$, then for $t\ge s$,
\[
 y(t)\le K(t,s)y(s)+\int_s^t K(t,\tau)g(\tau)\,d\tau,\qquad
 K(t,s)=\exp\!\left(-b(t-s)+\int_s^t a(\tau)\,d\tau\right).
\]
The same conclusion holds for continuous $y$ satisfying the corresponding integral inequality with kernel $e^{-b(t-s)}$ and integrand $ay+g$. If $a\in L^1(s,\infty)$ then $K(t,\tau)\le e^{\|a\|_{L^1(s,\infty)}}e^{-b(t-\tau)}$ for $s\le\tau\le t$.
\end{lemma}
This is the integrating-factor form of Gronwall's inequality~\cite[Appendix B.2]{Evans}. We use $b=0$ to control a logarithm of the density-gradient norm and $b>0$ to recover decay, first for that gradient and later for higher derivatives along the flow.

\begin{remark}\label{rem:wall}
For a unit tangent vector $\tau$, differentiating $u\cdot n=0$ along the wall gives
\[
 2D(u)n\cdot\tau=((\cu u)\times n)\cdot\tau-2u\cdot\partial_\tau n,
 \qquad D(u)=(\nabla u+\nabla u^T)/2 .
\]
Thus curvature can contribute to tangential traction under \eqref{eq:bc}. Impermeability conserves mass, and homogeneous Neumann data for the director are natural for the elastic energy without surface anchoring. The Neumann density test is tangent to the wall, where the elastic traction is normal because $\partial_n d=0$. Friction changes the viscous boundary term; no-slip data generally exclude the Neumann test and change the boundary data of the pressure-corrected velocity. Simple connectivity removes the harmonic velocity kernel in Lemma~\ref{pre:div} and is required by the continuation theorem. Prescribing the director at the wall would also change the admissible equilibria.
\end{remark}

\section{Proofs}\label{sec:proofs}

\subsection{Energy dissipation and the density cross term}\label{sec:low}

We first derive the energy balance and a pressure estimate. Under the global hypotheses of Theorem~\ref{thm:first} these estimates give time integrability on the half-line.

Write $D_u=\nu\|\dv u\|_2^2+\mu\|\cu u\|_2^2$ for viscous dissipation.

\begin{lemma}[Low-order energy and dissipation]\label{lem:energy}
On the interval of existence the relative energy satisfies
\begin{equation}\label{eq:energy}
 \frac{d}{dt}\int_\Omega\left(\tfrac12\rho|u|^2+\tfrac12|\nabla d|^2+G(\rho)\right)dx
 +D_u+\|\Delta d+|\nabla d|^2d\|_2^2=0 .
\end{equation}
For $M\ge\bar\rho$ and $0\le r\le M$, $G(r)\sim |r-\bar\rho|^2$ with constants uniform in $r$. Moreover $\|u\|_{H^1}^2\le C D_u$ and $\|\nabla d\|_{H^1}^2\le C(\|\Delta d+|\nabla d|^2d\|_2^2+\|\nabla d\|_4^4)$.
\end{lemma}

\begin{proof}
Multiply the momentum equation by $u$. The elastic force contributes $-\int_\Omega (u\cdot\nabla d)\cdot\Delta d$. Since $|d|=1$, both $d_t$ and each $\partial_i d$ are orthogonal to $d$. Integrating by parts using $\partial_n d=0$, and then substituting the director equation, gives
\begin{align*}
 \frac{d}{dt}\frac12\|\nabla d\|_2^2
   &=-\int_\Omega d_t\cdot(\Delta d+|\nabla d|^2d)\,dx\\
   &=-\|\Delta d+|\nabla d|^2d\|_2^2+\int_\Omega (u\cdot\nabla d)\cdot\Delta d\,dx .
\end{align*}
For the fluid terms, the continuity equation and impermeability give
\[
 \frac{d}{dt}\int_\Omega\tfrac12\rho|u|^2
 =\int_\Omega \rho u\cdot u_t
       +\tfrac12\int_\Omega \rho u\cdot\nabla |u|^2
 =\int_\Omega \rho\dot u\cdot u .
\]
The identity $\rho G'(\rho)-G(\rho)=p$ extends to zero by continuity. Hence
$\partial_tG+\dv(Gu)=-p\,\dv u$. Integration cancels the pressure work $\int_\Omega P\,\dv u$, since $\int_\Omega\dv u=0$. Integrating the two terms of $\LL=\nu\nabla\dv-\mu\cu\cu$ separately yields
\[
 \int_\Omega u\cdot\LL u=-D_u+
 \int_{\partial\Omega}\big[\nu(\dv u)(u\cdot n)-\mu(n\times\cu u)\cdot u\big]\,dS=-D_u .
\]
Adding the director identity cancels the two integrals containing $(u\cdot\nabla d)\cdot\Delta d$ and gives \eqref{eq:energy}.

The ratio $G(r)/(r-\rn)^2$ extends continuously to $r=\rn$ with value $P'(\rn)/(2\rn)>0$ and is positive on $[0,M]$. Its minimum and maximum on this compact range give the two bounds for $G$. The slip div--curl inequality on a simply connected domain gives $\|u\|_{H^1}^2\le C D_u$ by Lemma~\ref{pre:div}. For the director, subtract $\av d$ and use Lemma~\ref{pre:neu} with $(k,b)=(0,2)$ to obtain $\|\nabla d\|_{H^1}\le C\|\Delta d\|_2$. The director estimate now follows from \eqref{eq:tension-split}.
\end{proof}

\begin{lemma}[Boundary terms and pressure control]\label{lem:boundary}
At each positive time let $\Delta\psi=\rho-\rn$, $\partial_n\psi=0$, $\langle\psi\rangle=0$, and $\Phi=\int_\Omega\rho u\cdot\nabla\psi\,dx$. Whenever $\rho(t,\cdot)\le M$, $|\Phi(t)|$ is bounded by $C_M$ times the relative energy at $t$, and the following inequality holds for almost every such $t$
\begin{equation}\label{crossineq}
 -\Phi'+c_M\|\rho-\rn\|_2^2\le C_M(D_u+\|\nabla d\|_4^4).
\end{equation}
\end{lemma}

\begin{proof}
Let $\Delta\psi=\rho-\rn$, $\Delta\phi=\dv(\rho u)$ with both potentials mean zero and both normal derivatives zero. Mass conservation and impermeability give compatibility and $\psi_t=-\phi$. For $\Phi=\int_\Om\rho u\cdot\nabla\psi$, Neumann energy estimates imply
\begin{align*}
 |\Phi|&\le C_M\|\sqrt\rho u\|_2\|\rho-\rn\|_2
       \le C_M\int_\Omega\left(\tfrac12\rho|u|^2+G(\rho)\right)dx,\\
 \|\nabla\phi\|_2^2&=\int_\Omega\rho u\cdot\nabla\phi\,dx\le\|\rho u\|_2\|\nabla\phi\|_2 .
\end{align*}
The elastic stress has components $\mathsf T(d)_{ij}=\partial_i d\cdot\partial_j d-\tfrac12|\nabla d|^2\delta_{ij}$. Its divergence has components $\partial_i d\cdot\Delta d$. With $\mathsf K=\rho u\otimes u+\mathsf T(d)$, the conservative momentum equation reads
\[
 (\rho u)_t=-\dv\mathsf K-\nabla P+\nu\nabla\dv u-\mu\cu\cu u .
\]
The product rule gives $\Phi'=\int_\Omega(\rho u)_t\cdot\nabla\psi-\|\nabla\phi\|_2^2$. Writing $\mathsf K:D^2\psi=\sum_{i,j}\mathsf K_{ij}\partial_{ij}\psi$, we integrate the momentum equation against $\nabla\psi$.
\begin{align*}
 -\int_\Omega\dv\mathsf K\cdot\nabla\psi
   &=\int_\Omega\mathsf K:D^2\psi
       -\int_{\partial\Omega}(\mathsf K n)\cdot\nabla\psi\,dS,\\
 \int_\Omega(\nu\nabla\dv u-\nabla P)\cdot\nabla\psi
   &=\int_\Omega(P-\nu\dv u)(\rho-\rn)
       +\int_{\partial\Omega}(\nu\dv u-P)\partial_n\psi\,dS,\\
 -\mu\int_\Omega\cu\cu u\cdot\nabla\psi
   &=-\mu\int_{\partial\Omega}(n\times\cu u)\cdot\nabla\psi\,dS .
\end{align*}
Here $\cu\nabla\psi=0$. The first boundary integrand vanishes because $(\rho u\otimes u)n=0$ and $\mathsf T(d)n=-|\nabla d|^2 n/2$, whereas $\nabla\psi$ is tangent. The remaining boundary integrals vanish by $\partial_n\psi=0$ and $n\times\cu u=0$. Since $\int_\Omega(\rho-\rn)=0$, the resulting identity is
\begin{equation}\label{cross}
 \Phi'=\int_\Om (P(\rho)-P(\rn))(\rho-\rn)-\nu\int_\Om (\dv u)(\rho-\rn)
    +\int_\Om (\rho u\otimes u+\mathsf T(d)):D^2\psi-\|\nabla\phi\|_2^2 .
\end{equation}
On compact positive-time intervals $\rho_t\in L^\infty_tL^2_x$, $u\in L^\infty_tH^2_x$ and $(\rho u)_t\in L^2_tL^2_x$. The product rule and the weak Neumann equations justify the calculation for the stated class of strong solutions.

By Lemma~\ref{pre:neu}, $\|D^2\psi\|_2\le C\|\rho-\rn\|_2$ and $\|\rho(t)-\rn\|_2\le C(\Om,M)$ whenever $\rho(t,\cdot)\le M$. In particular,
\[
 \left|\int_\Om(\rho u\otimes u):D^2\psi\right|
 \le C\,M\|u\|_4^2\|\rho-\rn\|_2\le C_M D_u .
\]

Let $c_0$ be the minimum of $(P(s)-P(\bar\rho))/(s-\bar\rho)$ on $[0,M]$, extending the ratio by $P'(\bar\rho)$ at the mean. In particular the value at $s=0$ is $P(\bar\rho)/\bar\rho>0$. In \eqref{cross} use
\begin{align*}
 \nu\left|\int_\Omega(\dv u)(\rho-\rn)\right|
     &\le \tfrac{c_0}{4}\|\rho-\rn\|_2^2+C_M D_u,\\
 \left|\int_\Omega \mathsf T(d):D^2\psi\right|
     &\le C_\Omega\|\nabla d\|_4^2\|\rho-\rn\|_2
      \le \tfrac{c_0}{4}\|\rho-\rn\|_2^2+C_M\|\nabla d\|_4^4 .
\end{align*}
Finally $\|\nabla\phi\|_2^2\le M^2\|u\|_2^2\le C_M D_u$. Inserting these estimates in \eqref{cross} leaves at least $c_0\|\rho-\rn\|_2^2/2$ from the pressure and proves \eqref{crossineq}.
\end{proof}

\subsection{Proof of low-order exponential decay}\label{sec:restart}
Fix a Neumann--Sobolev constant $C_{\mathrm{Neumann}}$ with $\|\nabla v\|_6\le C_{\mathrm{Neumann}}\|\Delta v\|_2$ for vector-valued $H^2$ maps with $\partial_n v=0$ (Lemmas~\ref{pre:neu} and~\ref{pre:sob}). We use the product constant
\[
 C_{\rm abs}=|\Omega|^{1/6}C_{\mathrm{Neumann}}^2,\qquad
 \|\nabla d\|_3\|\nabla d\|_6\le C_{\rm abs}\|\Delta d\|_2^2 .
\]

\begin{lemma}[Small-energy continuation and exponential decay]\label{lem:restart}
Fix $M\ge\bar\rho$ and $D\ge1$. Suppose the data at time $s\ge0$ form a regular state with $\rho(s)\le M$ and $\|\nabla u(s)\|_2^2+\|\Delta d(s)\|_2^2\le D$. There exists $e_*(M,D)>0$ such that, if the relative energy at $s$ is less than $e_*(M,D)$, this state has a unique global strong continuation. Starting at $s+1$, subtracting a fixed multiple of the density cross term from the relative energy gives a comparable functional that decays exponentially at rate $\eta_0$. For $t\ge s+2$,
\[
 \|\nabla u(t)\|_2^2+\|\Delta d(t)\|_2^2
 \le\left[\int_\Omega\left(\tfrac12\rho|u|^2+\tfrac12|\nabla d|^2+G(\rho)\right)(t-1,x)\,dx\right]^{1/2}.
\]
The threshold may also depend on $\bar\rho,\Omega$ and the physical parameters. The exponent $\eta_0>0$ depends only on $M,\bar\rho,\Omega$ and the physical parameters.
\end{lemma}

\begin{proof}
Put $\widehat\rho=\max(M,\bar\rho+1)$. Denote by $\varepsilon_{\rm low}(R,D)$ the minimum of the continuation, time-weighted and third-derivative thresholds in Theorem~\ref{pre:restart}, evaluated at initial density cap $R$ and both squared derivative bounds equal to $D$. The first restart uses $(\widehat\rho,D)$ and supplies the density cap $2\widehat\rho$ on the continuation. Later restarts use $(2\widehat\rho,1)$. Choose
\[
 0<e_*(M,D)<\min\big\{1,\varepsilon_{\rm low}(\widehat\rho,D),
 \varepsilon_{\rm low}(2\widehat\rho,1),(2C_{\rm abs})^{-4}\big\}.
\]
Write $e_*=e_*(M,D)$ during this proof.

At $s$ the density and pressure traces are in $W^{1,q}$ and the velocity and director satisfy their boundary conditions. If the relative energy at $s$ is zero, the data at $s$ already give the constant equilibrium. Otherwise start the small-energy global solution at $s$. On a compact subinterval where both solutions exist, let $t_*$ be the supremum of times up to which the two trajectories agree. Local uniqueness in~\cite[Lemma 2.1]{LZ} gives agreement immediately to the right of $s$. If $t_*$ is an interior time, continuity of the positive-time traces gives identical regular data there. Applying the same local uniqueness at $t_*$ extends agreement past it. The two solutions therefore agree throughout their common interval. The continuation has density bounded by $2\widehat\rho$ for all subsequent times. The first time-weighted estimate of Theorem~\ref{pre:restart} gives
\begin{equation}\label{eq:weighted-velocity-director}
 \sup_{\tau\ge0}\min(\tau,1)\big(\|\nabla u\|_2^2+\|\Delta d\|_2^2\big)(s+\tau)\le \left[\int_\Omega\left(\tfrac12\rho|u|^2+\tfrac12|\nabla d|^2+G(\rho)\right)(s,x)\,dx\right]^{1/2}.
\end{equation}
The same thresholds and low-order estimates apply at later starting times because they are independent of the size of the $W^{1,q}$ density trace.

On $[s+1,\infty)$, \eqref{eq:weighted-velocity-director} gives $\|\Delta d\|_2\le e_*^{1/4}$. Lemma~\ref{pre:interp} and the definition of $C_{\rm abs}$ give
\[
 \|\nabla d\|_4^2\le\|\nabla d\|_3\|\nabla d\|_6\le C_{\rm abs}e_*^{1/4}\|\Delta d\|_2\le\tfrac12\|\Delta d\|_2.
\]
By \eqref{eq:tension-split} and this bound, the tension controls both the full Laplacian and the quartic term.
\[
 \|\Delta d\|_2\le 2\|\Delta d+|\nabla d|^2d\|_2,\qquad
 \|\nabla d\|_4^4\le\|\Delta d+|\nabla d|^2d\|_2^2 .
\]
Neumann regularity then controls $\|\nabla d\|_{H^1}$ by the same tension norm.

Apply Lemma~\ref{lem:boundary} with density cap $2\widehat\rho$. Let $C_1$ be its bound for the absolute value of the cross term relative to the energy. Write $C_M,c_M$ for the constants of \eqref{crossineq} evaluated at this cap. Choose $\kappa>0$ with $\kappa C_1\le1/2$ and $\kappa C_M\le1/2$. Subtracting $\kappa\int_\Omega\rho u\cdot\nabla\psi\,dx$ from the relative energy thus leaves between one half and three halves of its original value. Adding $\kappa$ times \eqref{crossineq} to \eqref{eq:energy} gives
\[
\begin{aligned}
 &\frac{d}{dt}\int_\Omega
   \left(\tfrac12\rho|u|^2+\tfrac12|\nabla d|^2+G(\rho)-\kappa\rho u\cdot\nabla\psi\right)dx\\
 &\hspace{2em}+\tfrac12D_u+\tfrac12\|\Delta d+|\nabla d|^2d\|_2^2
              +\kappa c_M\|\rho-\rn\|_2^2\le0 .
\end{aligned}
\]
The slip Poincar\'e estimate, the preceding Neumann bound and $G(\rho)\le C_M|\rho-\rn|^2$ give
\[
 \int_\Omega\!\left(\tfrac12\rho|u|^2+\tfrac12|\nabla d|^2+G(\rho)\right)dx
 \le C_2\big(D_u+\|\Delta d+|\nabla d|^2d\|_2^2+\|\rho-\rn\|_2^2\big).
\]
Since the corrected integral is at most three halves of the left side, the dissipation in its differential inequality dominates $\eta_0$ times that integral with
$\eta_0=2\min\{1/2,\kappa c_M\}/(3C_2)$. The constants here depend only on $M,\bar\rho,\Omega$ and the physical parameters. The derivative bound $D$ enters the initial energy threshold. Gronwall's inequality and integration of the same differential inequality from $t$ to infinity give
\begin{align}
 \int_\Omega\left(\tfrac12\rho|u|^2+\tfrac12|\nabla d|^2+G(\rho)\right)(t,x)\,dx
     &\le Ce^{-\eta_0t},\label{eq:relative-energy-decay}\\
 \int_t^\infty\!\left(D_u+\|\Delta d+|\nabla d|^2d\|_2^2+\|\rho-\rn\|_2^2\right)(\tau)\,d\tau
     &\le Ce^{-\eta_0t}.\label{eq:low-exp}
\end{align}
Every $s'\ge s+1$ satisfies $\|\nabla u(s')\|_2^2+\|\Delta d(s')\|_2^2<1$ and the relative energy has not increased since $s$. The energy estimate by itself controls one fewer spatial derivative than \eqref{eq:goal}. We recover that derivative at a given time $t$ by starting \eqref{eq:weighted-velocity-director} at $s'=t-1$ with the second density cap chosen above. After one unit of elapsed time the weight equals one. Uniqueness then gives
\begin{equation}\label{eq:slide}
 \|\nabla u(t)\|_2^2+\|\Delta d(t)\|_2^2\le Ce^{-\eta_0(t-1)/2},\qquad t\ge s+2 .
\end{equation}
\end{proof}
\begin{proof}[Proof of Theorem~\ref{thm:first}]
Assume \eqref{ass:global} and take $M=\sup_{t\ge0}\|\rho(t)\|_\infty$. By \eqref{eq:energy}, $D_u$ and the squared $L^2$ norm of the director tension are integrable in time. The second hypothesis in \eqref{ass:global} and the identity \eqref{eq:tension-split} therefore give
\[
 \int_1^\infty \big(D_u(t)+\|\Delta d(t)\|_2^2\big)\,dt<\infty .
\]
To estimate the density fluctuation, integrate \eqref{crossineq} from $1$ to $R>1$.
\[
 c_M\int_1^R\|\rho-\bar\rho\|_2^2\,dt
 \le \Phi(R)-\Phi(1)+C_M\int_1^R(D_u+\|\nabla d\|_4^4)\,dt .
\]
Lemma~\ref{lem:boundary} and the energy law bound both endpoint values of $\Phi$ uniformly in $R$. Letting $R\to\infty$ gives $\int_1^\infty\|\rho-\rn\|_2^2\,dt<\infty$. Since $\rho\le M$, Lemma~\ref{lem:energy} gives
\[
\begin{aligned}
 &\int_\Omega\!\left(\tfrac12\rho|u|^2+\tfrac12|\nabla d|^2+G(\rho)\right)dx
       +\|\nabla u\|_2^2+\|\Delta d\|_2^2\\
 &\qquad\le C_M\big(\|\rho-\rn\|_2^2+D_u+\|\Delta d\|_2^2\big).
\end{aligned}
\]
The right-hand side is integrable on $[1,\infty)$. Hence at some regular time $s\ge1$ the left-hand side is less than $\min\{1,e_*(M,1)\}$. Lemma~\ref{lem:restart} identifies the given solution with its small-energy continuation from $s$. Estimates \eqref{eq:relative-energy-decay} and \eqref{eq:slide} give the energy rate $\eta_0$ and the squared derivative rate $\eta_0/2$, respectively. Using $G(\rho)\ge c_M|\rho-\bar\rho|^2$ and $\|\nabla^2d\|_2\le C\|\Delta d\|_2$ gives \eqref{eq:goal} for every $t\ge s+2$. Strong-solution regularity on $[1,s+2]$ gives both estimates for every $t\ge1$ after increasing the prefactor.
\end{proof}
\subsection{Material estimates and a lower bound for the density}\label{sec:positive}

The proof of Theorem~\ref{thm:first} gives a time after which the given solution agrees with the continuation of Lemma~\ref{lem:restart}. With $M$ as in Theorem~\ref{thm:first}, put $\widehat\rho=\max\{M,\bar\rho+1\}$. The consecutive unit intervals $I_n=[n,n+1]$ cover the continuation for all sufficiently large times. Starting the time-weighted estimate at $n-1$ gives a uniform estimate on each $I_n$. Recall that $F=(2\mu+\lambda)\dv u-(P(\rho)-P(\bar\rho))$ and $\omega=\cu u$.

\begin{lemma}[Higher-order energy and flux estimates on a unit interval]\label{lem:material}
Let $(\rho,u,d)$ satisfy the hypotheses of Theorem~\ref{thm:first}. Then for every sufficiently large integer $n$,
\begin{align}
 &\sup_{I_n}\big(\|\rho-\rn\|_2+\|u\|_{H^1}+\|\nabla d\|_{H^2}
      +\|\sqrt\rho\dot u\|_2+\|\nabla d_t\|_2\big)
       \le Ce^{-cn},\label{base1}\\
 &\int_{I_n}(\|\nabla\dot u\|_2^2+\|d_{tt}\|_2^2)\,dt\le Ce^{-cn}.\label{base2}
\end{align}
The flux and vorticity satisfy $\|(F,\omega)\|_{L^2(I_n;W^{1,6})}\le Ce^{-cn}$. Here and below the constants $C,c>0$ can change from line to line and are independent of $n$. Moreover, $\|u(t)\|_{W^{1,6}}+\|d(t)-d_\infty\|_{H^3}\le Ce^{-ct}$ for $t\ge1$ and some $d_\infty\in\mathbb S^2$. These assertions allow vacuum.
\end{lemma}

\begin{proof}
Lemma~\ref{lem:restart} bounds the density by $2\widehat\rho$ after the first restart. By \eqref{eq:slide} the sum of the two squared derivative norms at $n-1$ is below one for all sufficiently large $n$. Take $s=n-1$ as the new starting time, with both derivative caps equal to one. By \eqref{eq:relative-energy-decay} the relative energy at $n-1$ is at most $Ce^{-\eta_0(n-1)}$. On $I_n$ the elapsed time belongs to $[1,2]$, where $\sigma=1$. The two time-weighted estimates of Theorem~\ref{pre:restart} therefore give
\begin{align*}
 \sup_{I_n}(\|\sqrt\rho\dot u\|_2+\|\nabla d_t\|_2)&\le Ce^{-\eta_0(n-1)/4},\\
 \int_{I_n}(\|\nabla\dot u\|_2^2+\|d_{tt}\|_2^2)\,dt
    &\le C\big(e^{-\eta_0(n-1)/2}+e^{-\eta_0(n-1)}\big).
\end{align*}
The constants in both estimates are uniform in the restart time.

With the same caps the relative energy at $n-1$ is eventually below $\varepsilon_1$. By \eqref{eq:LZ-third}, Neumann regularity and \eqref{eq:slide},
\begin{align*}
 \|\nabla^3d(t)\|_2^2
 &\le C\|\nabla d_t(t)\|_2^2
    +C\big(1+\|\nabla u(t)\|_2^2+\|\nabla u(t)\|_2^4\big)\|\Delta d(t)\|_2^2\\
 &\le Ce^{-\eta_0(n-1)/2},\qquad t\in I_n .
\end{align*}
Suprema of time derivatives are essential suprema. The lower spatial norms follow from \eqref{eq:relative-energy-decay}, \eqref{eq:slide} and the tangent-field estimate of Lemma~\ref{pre:sob}.

In Lemma~\ref{pre:flux} take $\|\rho\dot u\|_6\le2\widehat\rho\|\dot u\|_6$ on the continued solution and estimate the director product by $\|\nabla d\|_\infty\|\nabla^2 d\|_6$. This gives
\[
 \|\nabla F\|_6+\|\nabla\omega\|_6
 \le C\big(\|\nabla\dot u\|_2+\|\nabla u\|_2^2+
          \|\nabla d\|_\infty\|\nabla^2 d\|_6+\|\nabla u\|_2\big).
\]
Also $\|F\|_2+\|\omega\|_2\le Ce^{-ct}$. Let $K_n=\sup_{I_n}(\|\nabla d\|_{H^2}+\|\nabla u\|_2)$. The two Sobolev embeddings in Lemma~\ref{pre:sob} give $\|\nabla d\|_\infty+\|\nabla^2 d\|_6\le C\|\nabla d\|_{H^2}$. Integrating over $I_n$ gives
\[
 \int_{I_n}(\|\nabla F\|_6^2+\|\nabla\omega\|_6^2)
 \le C\int_{I_n}\|\nabla\dot u\|_2^2+C(K_n^2+K_n^4).
\]
By \eqref{base1}--\eqref{base2} the right-hand side decays exponentially. Applying $\|h\|_6\le C(\|\nabla h\|_6+\|h\|_2)$ to $F,\omega$ now yields
\begin{equation}\label{flux}
 \|\,(F,\omega)\,\|_{L^2(I_n;W^{1,6})}\le Ce^{-cn}.
\end{equation}

The last estimate of Lemma~\ref{pre:flux} yields $\|u(t)\|_{W^{1,6}}\le Ce^{-ct}$. Indeed, \eqref{base1} controls both $\|\rho\dot u\|_2$ and $\big\||\nabla d|\,|\nabla^2d|\big\|_2$, while interpolation with the density upper bound gives $\|p\|_6\le C\|\rho-\rn\|_2^{1/3}$. To identify the limiting director, integrate the director equation in \eqref{eq:model} over the domain. The term $\int_\Omega\Delta d$ vanishes, so
\[
 |\tfrac{d}{dt}\av d(t)|\le |\Omega|^{-1}\big(\|u(t)\|_2\|\nabla d(t)\|_2+\|\nabla d(t)\|_2^2\big)\le Ce^{-ct}.
\]
Consequently $\av d$ tends to a vector $d_\infty$ with $|\av d-d_\infty|\le Ce^{-ct}$. The identity
$1-|\av d|^2=\av{|d-\av d|^2}\le C\|\nabla d\|_2^2$ gives $|d_\infty|=1$. Poincar\'e and \eqref{base1} now give $\|d-d_\infty\|_{H^3}\le Ce^{-ct}$ on the tail.

Summing \eqref{base2} over the intervals meeting $[t,\infty)$ yields, for all sufficiently large $t$,
\begin{equation}\label{eq:material-tail-final}
 \int_t^\infty (\|\nabla\dot u\|_2^2+\|d_{tt}\|_2^2)\,ds\le Ce^{-ct}.
\end{equation}
The pointwise bounds for $u,d$ above also give, by Morrey's inequality, exponential convergence of $u$ in $C^{0,1/2}$ and of $d$ in $C^{1,1/2}$, including when vacuum is present. On a compact interval $[1,T]$ these spatial norms are bounded by strong-solution regularity; hence their decay estimates hold for $t\ge1$.
\end{proof}

\begin{proof}[Proof of Corollary~\ref{cor:transport}]
The characteristic argument in~\cite[Lemma 3.4, (3.54)]{LWZMHD} uses the effective viscous flux to estimate the density. For the power law in \eqref{eq:model}, the reciprocal pressure satisfies a linear equation along each particle of positive density.

Fix $\tau>0$. On compact positive-time intervals the strong-solution regularity gives $u\in L^1_t W^{1,\infty}_x$. The velocity is tangent to the wall, so the flow preserves $\overline\Omega$. Along it the continuity equation gives $\rho(t,X)=\rho(\tau,x)\exp(-\int_\tau^t\dv u(s,X(s;\tau,x))\,ds)$. This identity holds for every starting point by spatial continuity. In particular a particle of positive density stays positive at each finite time.

Put $k_0=\gamma/\nu$ and $b=k_0 P(\bar\rho)>0$. Choose $0<c<\min\{b,c_F\}$, where $c_F>0$ is a decay exponent in \eqref{flux}. By $W^{1,6}\hookrightarrow L^\infty$, Cauchy--Schwarz on each late unit interval and summation of a geometric series give
\[
 L_\tau=\int_\tau^\infty e^{c(s-\tau)}\|F(s)\|_\infty\,ds<\infty .
\]
The integral over the initial compact part is finite by the same positive-time regularity. Along a positive-density particle set $q_\rho=(\bar\rho/\rho)^\gamma-1$. Since $\nu\dv u=F+p$ and $p(1+q_\rho)=-P(\bar\rho)q_\rho$, the continuity equation becomes
\begin{equation}\label{eq:reciprocal-pressure}
 D_t q_\rho+(b-k_0 F)q_\rho=k_0 F .
\end{equation}
The integrating factor bounds the propagator from $s$ to $t$ by $e^{k_0 L_\tau}e^{-b(t-s)}$. Variation of constants thus gives
\[
 |q_\rho(t,X(t;\tau,x))|\le e^{k_0 L_\tau}e^{-c(t-\tau)}
      \big(|q_\rho(\tau,x)|+k_0 L_\tau\big).
\]
For $\rho(\tau,x)\ge m$ we have $|q_\rho(\tau,x)|\le 1+(\bar\rho/m)^\gamma$. With $M$ from Theorem~\ref{thm:first}, both $\rho(t,X)$ and $\bar\rho$ lie in $(0,M]$. The absolute derivative of $r\mapsto(\bar\rho/r)^\gamma-1$ there is at least $\gamma\bar\rho^\gamma/M^{\gamma+1}$. The mean value theorem now gives \eqref{eq:particle-density}.

For part (2), consider the particle starting at the initial vacuum point $x_0$. Tangency and $u\in L^1(0,T;W^{1,\infty})$ give a bi-Lipschitz flow of $\bar\Omega$. The latter integrability follows from the stated gradient bound, the slip Poincar\'e inequality and the boundedness of $\Omega$. For solutions started at time zero by the small-energy theorem, the required time integral of $\|\nabla u\|_\infty$ follows from~\cite[Lemma~3.9, (104)]{LZ}. Along almost every trajectory we have
\[
 e^{-K_T}\rho_0(x)\le\rho(t,X(t;0,x))\le e^{K_T}\rho_0(x),\qquad
 K_T=\int_0^T\|\dv u\|_\infty\,ds.
\]
Continuity of the two sides in $x$ extends these inequalities to $x_0$. A vacuum set of positive measure also retains positive measure under this flow. Since $\|\rho(t)-\rn\|_\infty\ge\bar\rho$, the first inequality in Lemma~\ref{pre:interp} gives
\[
 \|\rho-\rn\|_\infty\le C\|\nabla\rho\|_r^{1-\vartheta}\|\rho-\rn\|_2^\vartheta+C\|\rho-\rn\|_2,
 \qquad \vartheta/(1-\vartheta)=2(1/3-1/r),
\]
where $\|\rho-\rn\|_2\le Ce^{-\eta_0t/2}$ by \eqref{eq:relative-energy-decay}. Once $C\|\rho-\rn\|_2\le\bar\rho/2$, the vacuum point gives
\[
 \|\nabla\rho(t)\|_r
 \ge c_r\|\rho(t)-\rn\|_2^{-\vartheta/(1-\vartheta)}
 \ge c'_r e^{\eta_0(1/3-1/r)t}.
\]
On the remaining compact interval $\|\nabla\rho(t)\|_r$ is continuous. It is positive at each time because the density has positive mass and still vanishes at the transported vacuum point.
\end{proof}

\begin{lemma}[Positive lower bound and damping of the density gradient]\label{lem:density}
Under the hypotheses of Lemma~\ref{lem:material}, assume $\inf_{\bar\Omega}\rho_0>0$. Then $\inf_{x,t}\rho(x,t)>0$, and $\|\rho(t)-\rn\|_\infty+\|\nabla\rho(t)\|_q\le Ce^{-ct}$ for $t\ge1$.
\end{lemma}

\begin{proof}
If $\inf\rho_0>0$, continuity in $W^{1,q}$ gives a uniform positive lower bound on a short initial interval. Choose $\tau$ in that interval and $m=\min_{\overline\Omega}\rho(\tau)>0$. Every particle then satisfies \eqref{eq:particle-density}, and the flow maps $\overline\Omega$ onto itself. Hence $\|\rho(t)-\rn\|_\infty\le Ce^{-ct}$ for $t\ge\tau$. In particular $\rho\ge\bar\rho/2$ at all sufficiently late times. Positivity along trajectories and continuity on the intervening compact interval give a uniform lower bound $\rho\ge c_*>0$ for all times.

We next estimate the density gradient, which will enter the coefficients in the Schauder estimates. Put $y=\|\nabla\rho\|_q$ and $J=\|F\|_{W^{1,6}}+\|\omega\|_{W^{1,6}}+\|p\|_\infty+\|u\|_{H^1}$. Then $\|J\|_{L^2(I_n)}\le Ce^{-cn}$. The differentiated continuity equation tested by $|\nabla\rho|^{q-2}\nabla\rho$ gives
\begin{equation}\label{ydamp}
 y'+b_1 y\le C\|\nabla u\|_\infty y+CJ,\qquad b_1= a\gamma c_*^\gamma/\nu .
\end{equation}
To see the damping, put $g=\nabla\rho$ and use $\nu\nabla\dv u=\nabla F+P'(\rho)g$. Differentiating the continuity equation gives
\[
 D_t g+\nu^{-1}\rho P'(\rho)g
   =-(\nabla u)^{\!T}g-(\dv u)g-\nu^{-1}\rho\nabla F ,
\]
where $(\nabla u)_{ij}=\partial_j u_i$. Testing by $|g|^{q-2}g$, and integrating the transport term using $u\cdot n=0$, gives the exact balance
\begin{align*}
 \tfrac1q(y^q)' +\nu^{-1}\!\int_\Omega\rho P'(\rho)|g|^q
 &=-\int_\Omega |g|^{q-2}g\cdot(\nabla u)^Tg
   -\big(1-\tfrac1q\big)\int_\Omega(\dv u)|g|^q\\
 &\quad-\nu^{-1}\int_\Omega\rho|g|^{q-2}g\cdot\nabla F .
\end{align*}
The absolute value of the flux term, including $\nu^{-1}$, is bounded by $C\|\nabla F\|_q y^{q-1}$. Since $q<6$ and $\rho P'(\rho)/\nu\ge b_1$, division by $y^{q-1}$ gives \eqref{ydamp}. One can first replace $y$ by $(y^q+\varepsilon^q)^{1/q}$ and pass to the limit. Regularizing the differentiated transport equation on compact positive-time intervals justifies this test.

To estimate the factor $\|\nabla u\|_\infty$, Lemma~\ref{pre:div} with $k=1$ and $\nu\dv u=F+p$ gives
\[
 \|\nabla^2u\|_q\le C\big(\|F\|_{W^{1,q}}+\|\omega\|_{W^{1,q}}
                 +\|p\|_q+\|P'(\rho)g\|_q\big)\le C(J+y).
\]
The same identity gives $\|\dv u\|_\infty+\|\omega\|_\infty\le CJ$ by $W^{1,6}\hookrightarrow L^\infty$. Apply the logarithmic estimate of Lemma~\ref{pre:div} to $e^{\kappa t}u(t)$ with $\kappa>0$. Dividing by $e^{\kappa t}$ turns its additive constant into an integrable error. In the logarithm use
\[
 \log(e+C e^{\kappa t}(y+J))
 \le C+\kappa t+\log(e+y)+\log(e+J).
\]
Consequently
\[
 \|\nabla u\|_\infty\le CJ\log(e+y)+\Lambda_u(t),\qquad
 \Lambda_u=CJ(1+t+\log(e+J))+C\|\nabla u\|_2+Ce^{-\kappa t}.
\]

On each $I_n$ we have $\int_{I_n}(1+t)J\,dt\le C(1+n)e^{-cn}$ and $J\log(e+J)\le C(J+J^2)$, so $J,\Lambda_u$ are integrable on the tail. For $y_{\log}=\log(e+y)$, dropping the damping in \eqref{ydamp} gives $y_{\log}'\le CJy_{\log}+C(\Lambda_u+J)$. Hence
\[
 y_{\log}(t)\le
 \left(y_{\log}(T)+C\int_T^t(\Lambda_u+J)\,ds\right)
 \exp\!\left(C\int_T^tJ\,ds\right).
\]
Thus $y$ stays bounded and $\int_T^\infty\|\nabla u\|_\infty\,ds<\infty$. Choose a late integer $T$ and $0<c'<\min\{b_1,c\}$, where $\int_{I_n}J\,ds\le Ce^{-cn}$. Keeping the damping in \eqref{ydamp} and applying Lemma~\ref{pre:gron} gives
\begin{align*}
 y(t)&\le Ce^{-b_1(t-T)}y(T)+C\int_T^t e^{-b_1(t-s)}J(s)\,ds\\
 &\le Ce^{-c'(t-T)}
      \left(y(T)+\sum_{n=T}^\infty e^{c'(n+1-T)}\int_{I_n}J(s)\,ds\right)
 \le C_T e^{-c'(t-T)} .
\end{align*}
Here $C$ includes $\exp(C\int_T^\infty\|\nabla u\|_\infty)$. The compact positive-time bounds extend the estimates to $t\ge1$.
\end{proof}

\begin{proof}[Proof of Theorem~\ref{thm:second}(1)]
Lemma~\ref{lem:density} gives a positive lower bound for the density and decay of its gradient. Combining this with the velocity and director estimates of Lemma~\ref{lem:material} gives

\begin{equation}\label{rboot}
 \|\rho(t)-\rn\|_{W^{1,q}}+\|u(t)\|_{W^{1,6}}+\|d(t)-d_\infty\|_{H^3}\le Ce^{-ct},\qquad t\ge1 .
\end{equation}
\end{proof}

\paragraph{Further finite-order consequences.}
For the same $q\in(3,6)$ the div--curl estimate $\|\nabla^2u\|_q\le C(y+J)$ above gives
\[
 \|\nabla^2u\|_{L^2(I_n;L^q)}+\|\nabla u\|_{L^2(I_n;L^\infty)}
       +\|u_t\|_{L^2(I_n;H^1)}\le Ce^{-cn}.
\]
For the last term use \eqref{base1}--\eqref{base2}, positivity, and
$\|\nabla(u\cdot\nabla u)\|_2\le C\|\nabla u\|_4^2+\|u\|_\infty\|\nabla^2u\|_2$.
The director equation and \eqref{base1} give pointwise-in-time exponential decay of $d_t$ in $H^1$. In $L^2(I_n;L^2)$ use
\[
 \Delta d_t=d_{tt}+u_t\cdot \nabla d+u\cdot\nabla d_t-2(\nabla d:\nabla d_t)d-|\nabla d|^2d_t,
 \qquad \partial_n d_t=0 .
\]
Each time slice satisfies
\[
 \|\Delta d_t\|_2\le \|d_{tt}\|_2+\|u_t\|_2\|\nabla d\|_\infty
   +(\|u\|_\infty+2\|\nabla d\|_\infty)\|\nabla d_t\|_2+\|\nabla d\|_\infty^2\|d_t\|_2 .
\]
Take the $L^2$ time norm and use \eqref{base1}--\eqref{base2}. Lemma~\ref{pre:neu} bounds $d_t-\av{d_t}$ in $H^2$, while $|\av{d_t}|\le |\Omega|^{-1/2}\|d_t\|_2$. Thus $\|d_t\|_{L^2(I_n;H^2)}\le Ce^{-cn}$. Applying it to $\Delta d=d_t+u\cdot \nabla d-|\nabla d|^2d$, using the $H^2$ product estimate in dimension three and subtracting the director limit, also yields
$\|d-d_\infty\|_{L^2(I_n;H^4)}+\|\nabla^2d\|_{L^2(I_n;L^\infty)}\le Ce^{-cn}$.
All these estimates apply on sufficiently late intervals with strictly positive initial density.

\subsection{Removing the spatial pressure gradient}\label{sec:potential-setup}
The difficulty at the next order is already visible if we differentiate $D_t\rho=-\rho\dv u$ twice in space. The resulting equation contains $-\rho D_x^2\dv u$, a third velocity derivative, while the velocity equation itself is forced by $\nabla P(\rho)$. We subtract the part of $u$ generated by the pressure gradient and estimate the parabolic equation for the remaining velocity.

With $\mathcal T$ from Lemma~\ref{pre:neu}, define $V=\nu^{-1}\mathcal T p$ and $z=u-V$. Direct differentiation gives
\[
 V\cdot n=0,\quad \cu V=0,\quad
 \dv V=\nu^{-1}(p-\av p),\quad
 \LL V=\nu\nabla\dv V-\mu\cu\cu V=\nabla p .
\]
Thus $z$ inherits both slip conditions. In the momentum equation $\LL V$ cancels $\nabla P$. In the continuity equation $-\rho\dv V$ equals $-\rho p/\nu+\rho\av p/\nu$.

With $a_1=1/\rho$ and $S_d=\nabla d\cdot\Delta d$ the system becomes
\begin{align}
 z_t-a_1\LL z+u\cdot\nabla z&=-V_t-u\cdot\nabla V-a_1S_d,\label{zeq}\\
 d_t-\Delta d&=g_d=-u\cdot \nabla d+|\nabla d|^2d,\label{deq}\\
 D_t\rho&=-f(\rho)-\rho\dv z+\rho\av p/\nu,
 \qquad f(\rho)=\rho(P(\rho)-P(\rn))/\nu.\label{req}
\end{align}
Here $f'(\rn)=\rn P'(\rn)/\nu=:b_0>0$. In \eqref{req} the spatially variable part of $\dv V$ produces the damping $f'(\rn)>0$, and the spatially constant correction is $\av p$. The remaining highest velocity derivative will fall on $\dv z$. For this separation to gain a derivative, we must estimate $V_t$ without differentiating the density once more in space. Since $D_tP=-\gamma P\dv u$, we have $P_t=-\dv(Pu)-(\gamma-1)P\dv u$. Applying $\mathcal T$ gives
\begin{equation}\label{vtime}
 \nu V_t=-\mathcal T\dv(Pu)-(\gamma-1)\mathcal T (P\dv u).
\end{equation}
Here $Pu$ is tangent to the wall. Thus the first term is a Neumann operator of order zero on a tangent vector field. Subsection~\ref{sec:ptop} treats the second term at the highest time derivative.

\paragraph{Mixed space--time norms.}
For a field $f$, exponential decay of its mixed derivatives through order $m$ means that there are $C,c>0$, $0<\theta<1$ and an integer $n_0$ such that on every $I_n=[n,n+1]$ with $n\ge n_0$,
\[
 \max_{|\beta|+j\le m}
 \|D_x^\beta\partial_t^j f\|_{C^{\theta,\theta/2}(\bar\Omega\times I_n)}
 \le Ce^{-cn}.
\]
Here $m\ge0$ is an integer. The constants and the H\"older exponent may depend on $m$ and are uniform in $n$. For $P(\rho)$ and $1/\rho$ subtract their equilibrium values. On compact intervals the corresponding regularity assertion requires the same norms to be finite. Products and smooth compositions on the positive density range obey the usual derivative estimates. A fixed number of adjacent intervals satisfies the same bound after adjustment of the constant.

The order-zero estimate for $\rho-\rn,u,d-d_\infty,\nabla d$ follows from \eqref{rboot}. Indeed all four fields have exponentially small spatial $C^\beta$ norm for some $0<\beta<1$. Their time derivatives are bounded in $L^\infty(I_n;L^2)$ by $Ce^{-cn}$. For $\rho_t,u_t,\nabla d_t$ use the continuity equation, $u_t=\dot u-u\cdot\nabla u$ with $\rho\ge c_*$, and \eqref{base1}; use \eqref{deq} for $d_t$. Thus $\|f(t)-f(s)\|_2\le Ce^{-cn}|t-s|$ for each of these fields. Lemma~\ref{pre:interp} with $L=0$ then gives $\|f(t)-f(s)\|_\infty\le Ce^{-cn}|t-s|^{\beta/(\beta+3/2)}$. Reducing the common exponent gives the required order-zero bound.

\subsection{The pressure potential at the top time derivative}\label{sec:ptop}
\begin{lemma}[Time derivatives of the Neumann pressure potential]\label{potential}
Suppose that $\rho-\rn,u,d-d_\infty,\nabla d$ satisfy the mixed derivative estimates through order $m$ and that \eqref{rboot} holds. Then $V,\nabla V,V_t$ satisfy the same estimates. On a compact interval the same conclusion holds with finite norms if the mixed derivatives are bounded, $\rho$ is bounded above and below by positive constants, and $\rho,u$ are uniformly bounded there in $W^{1,q},W^{1,6}$, respectively. In this assertion $d_\infty$ may be replaced by any fixed unit vector.
\end{lemma}
\begin{proof}
Fix a late slab $I_n$. The constants $C,c>0$ in the exponential estimates may change from line to line. For $s,t\in I_n$ set $\delta f=f(t)-f(s)$ and $\Delta t=|t-s|$. Choose $0<\theta<1$ common to the finitely many mixed derivative bounds of order $m$, decreasing it if necessary so that $\theta\le1-3/q$. We use $p=P-P(\bar\rho)$ and write $P_i=\partial_t^i P$, $p_i=\partial_t^i p$, $u_i=\partial_t^i u$.

\smallskip\noindent\emph{1. Spatial derivatives of $V$.}
Fix $0\le j\le m$ and write $k=m-j$. Since $\mathcal T$ is the fixed mean-normalized Neumann operator, $\nu\partial_t^jV=\mathcal T p_j$. Lemma~\ref{pre:neu} and the mixed derivative bounds for the pressure yield
\[
 \|\mathcal T p_j(t)\|_{C^{k+1,\theta}}\le C\|p_j(t)\|_{C^{k,\theta}}\le Ce^{-cn},
 \qquad
 \|\delta \mathcal T p_j\|_2\le C\|\delta p_j\|_2\le Ce^{-cn}(\Delta t)^{\theta/2}.
\]
For any field $U$ satisfying these two bounds with $k+1$ replaced by an integer $L\ge0$, Lemma~\ref{pre:interp} applied to $\delta U$ gives
\begin{equation}\label{eq:pot-difference}
 \|\delta U\|_{C^L}\le C\|\delta U\|_2^{\epsilon_L}
                      \|\delta U\|_{C^{L,\theta}}^{1-\epsilon_L}
            \le Ce^{-cn}(\Delta t)^{\epsilon_L\theta/2}.
\end{equation}
Taking $U=\mathcal T p_j$ and $L=k+1$ controls the time differences of every spatial derivative needed for $V$ and $\nabla V$. It remains to estimate $\partial_t^j V_t$ through spatial order $k$.

\smallskip\noindent\emph{2. Differentiate the pressure equation.}
Applying the product rule in \eqref{vtime} gives
\[
 \nu\partial_t^j V_t=-\mathcal T\dv\mathcal P_j
       -(\gamma-1)\sum_{i=0}^j\binom ji\mathcal T(P_i\dv u_{j-i}),
 \qquad \mathcal P_j=\sum_{i=0}^j\binom ji P_i u_{j-i}.
\]
Since $u\cdot n=0$ and the wall is fixed, $\mathcal P_j\cdot n=0$. Although $P$ may have a nonzero constant part, each summand contains a velocity factor. The product bounds and Lemma~\ref{pre:neu} therefore give
\[
 \|\mathcal T\dv \mathcal P_j(t)\|_{C^{k,\theta}}\le C\|\mathcal P_j(t)\|_{C^{k,\theta}}\le Ce^{-cn},\qquad
 \|\delta \mathcal T\dv \mathcal P_j\|_2\le\|\delta \mathcal P_j\|_2\le Ce^{-cn}(\Delta t)^{\theta/2}.
\]
If $k\ge1$ or $i\ge1$, we already control $\dv u_{j-i}$ in $C^0$ with time exponent $\theta/2$, since $j-i+1\le m$. Put $l=\max(k-1,0)$. By the spatial product estimate and the difference rule,
\begin{align*}
 \|P_i(t)\dv u_{j-i}(t)\|_{C^{l,\theta}}&\le C\|P_i(t)\|_{C^{l,\theta}}
                                  \|\dv u_{j-i}(t)\|_{C^{l,\theta}}\le Ce^{-cn},\\
 \|\delta(P_i\dv u_{j-i})\|_2&\le C\big(\|\delta P_i\|_\infty\|\dv u_{j-i}(t)\|_2
                +\|P_i(s)\|_\infty\|\delta\dv u_{j-i}\|_2\big)\le Ce^{-cn}(\Delta t)^{\theta/2}.
\end{align*}
Thus $\mathcal T(P_i\dv u_{j-i})$ is bounded by $Ce^{-cn}$ in $C^{k,\theta}$ and its time difference by $Ce^{-cn}(\Delta t)^{\theta/2}$ in $L^2$. Here $\mathcal T$ gains one spatial derivative, as needed when $k\ge1$.

\smallskip\noindent\emph{3. The highest time derivative, $j=m$ and $i=0$.}
Directly estimating $P\dv u_m$ would require one more spatial derivative of $u_m$. When $m\ge1$ use its zero normal trace to transfer the derivative:
\[
 \mathcal T (P\dv u_m)=\mathcal T\dv(Pu_m)-\mathcal T (u_m\cdot\nabla P).
\]
This identity holds in the weak Neumann formulation by the product rule and $(Pu_m)\cdot n=0$. The assumed mixed derivative estimates control both $u_m$ and $\nabla P$. In particular,
\begin{align*}
 \|\mathcal T (P\dv u_m)(t)\|_{C^\theta}
 &\le C\big(\|Pu_m\|_{C^\theta}+\|u_m\cdot\nabla P\|_{C^\theta}\big)\le Ce^{-cn},\\
 \|\delta \mathcal T (P\dv u_m)\|_2
 &\le \|\delta(Pu_m)\|_2+C\|\delta(u_m\cdot\nabla P)\|_2\le Ce^{-cn}(\Delta t)^{\theta/2}.
\end{align*}
At $m=0$ we use $\nabla P\in L^q$ and $u\in W^{1,6}$. Their bounds follow from \eqref{rboot} at late times and from the assumed $W^{1,q}$ density and $W^{1,6}$ velocity bounds on a compact interval. First use $\mathcal T :L^q\to W^{1,q}$ and Lemma~\ref{pre:sob} to obtain
\[
 \|\mathcal T (P\dv u)(t)\|_{C^{0,1-3/q}}
 \le C\|P(t)\|_\infty\|\dv u(t)\|_q\le Ce^{-cn} .
\]
To estimate the time difference, we arrange the products so that differences fall only on undifferentiated factors.
\[
 \delta \mathcal T (P\dv u)=\mathcal T\big((\delta P)\dv u(t)\big)
       +\mathcal T\dv\big(P(s)\delta u\big)-\mathcal T\big(\delta u\cdot\nabla P(s)\big).
\]
The vector field inside the divergence in the middle term is tangent to the wall. Using the two $L^2$ bounds of Lemma~\ref{pre:neu} and $q>3$, we find
\[
 \|\delta \mathcal T (P\dv u)\|_2
 \le C\|\delta P\|_\infty\|\dv u(t)\|_2
 +C\|\delta u\|_\infty\big(\|P(s)\|_2+\|\nabla P(s)\|_2\big)
 \le Ce^{-cn}(\Delta t)^{\theta/2}.
\]
This step uses time differences only of $P$ and $u$.

All terms of $\partial_t^j V_t$ now satisfy the two bounds in step 1 with $L=k$. Apply \eqref{eq:pot-difference} and take the minimum of the finitely many positive exponents $\epsilon_L\theta$. This gives a common spatial and parabolic time H\"older bound for every mixed derivative through order $m$. On compact strips the same estimates hold with the exponential factor replaced by a finite bound for the inputs.
\end{proof}

\subsection{Induction for the coupled system}\label{sec:induct}

\begin{lemma}[Time differentiation at a fixed slip wall]\label{lem:diff}
Fix $J=[s,t_1]$ and an integer $m\ge1$. Let $z_t-a_1\LL z+u\cdot\nabla z=f_z$ on $\bar\Omega\times J$ with the two velocity traces in \eqref{eq:bc}. Write $z_i=\partial_t^iz$ and $\beta=m-j+\theta$ for $1\le j\le m$, $0<\theta<1$. Assume $0<a_-\le a_1\le a_+$, the lower layers $z_i$, $0\le i<j$, have parabolic order $m-i+2+\theta$, and the coefficients and source admit the indicated time derivatives through order $j$. In the parabolic norms of Lemma~\ref{lem:wallreg} assume
\[
\begin{aligned}
 &\|a_1\|_{\beta;J}+\|u\|_{\beta;J}+\|\partial_t^j f_z\|_{\beta;J}<\infty,\\
 &\|\partial_t^i a_1\|_{\beta;J}+\|\partial_t^i u\|_{\beta;J}
 +\|\LL z_{j-i}\|_{\beta;J}+\|\nabla z_{j-i}\|_{\beta;J}<\infty
 \quad(1\le i\le j).
\end{aligned}
\]
Then on a smaller interval $z_j$ satisfies the same boundary conditions and
\[
 (\partial_t-a_1\LL+u\cdot\nabla)z_j
 =\partial_t^j f_z+\sum_{i=1}^j\binom ji
 [ (\partial_t^i a_1)\LL z_{j-i}-(\partial_t^i u)\cdot\nabla z_{j-i} ] .
\]
The resulting time derivative has parabolic order $\beta+2$. The estimate holds up to $s$ when the jet $z_j(s)$ computed from the equation satisfies the wall compatibility conditions and belongs to $C^{m-j+2,\theta}$.
\end{lemma}
\begin{proof}
Put $Z=z_{j-1}$ and $D_h f(t)=(f(t+h)-f(t))/h$. Form the forward difference of the equations at $t+h$ and $t$. With $f^{[j-1]}$ the entire forcing in the equation for $Z$, this gives
\[
 (\partial_t-a_1(t+h)\LL+u(t+h)\cdot\nabla)D_h Z
 = D_h f^{[j-1]}+(D_ha_1)\LL Z-(D_hu)\cdot\nabla Z .
\]
The wall is fixed, so $(D_h Z)\cdot n=0$ and $(\cu D_h Z)\times n=0$. For each factor $\phi$ we use $D_h\phi(t)=\int_0^1\partial_t\phi(t+\sigma h)\,d\sigma$. In particular $\|D_h Z\|_\infty\le\|\partial_t Z\|_\infty$, which is finite since $Z$ has parabolic order $\beta+3$. Lemma~\ref{lem:wallreg} and the product estimate give, on interior time strips $J'\Subset J$ and uniformly for small $|h|$,
\begin{align*}
 \|D_h Z\|_{\beta+2;J'}\le C\big(&\|\partial_t Z\|_{C^0(\bar\Omega\times J)}
     +\|\partial_t f^{[j-1]}\|_{\beta;J}\\
     &+\|\partial_t a_1\|_{\beta;J}\|\LL Z\|_{\beta;J}
      +\|\partial_t u\|_{\beta;J}\|\nabla Z\|_{\beta;J}\big).
\end{align*}
Here differentiating $f^{[j-1]}$ involves only the layers $z_0,\ldots,z_{j-1}$. Backward quotients give the same estimate up to the right endpoint after trimming from the left. Compactness at a smaller exponent identifies the limit with $\partial_t Z$ in distributions. The uniform seminorm bound passes to the limit at exponent $\beta$, and the product rule gives the stated equation.

On an initial strip, $\partial_t Z$ and $\nabla\partial_t Z$ have continuous traces by the preceding layer. At the initial time $s$ the equation prescribes
\[
 z_j(s)=\big[a_1\LL Z-u\cdot\nabla Z+f^{[j-1]}\big]_{t=s}.
\]
The up-to-initial-time estimate with this compatible jet and linear uniqueness identify the solution with $\partial_t Z$. The same argument applies to scalar Neumann data.
\end{proof}

\begin{lemma}[Propagation of one order of regularity]\label{lem:ind}
Let $m\ge0$ be an integer and let $\partial\Omega$ be smooth. Use the mixed norms of Section~\ref{sec:potential-setup}.
\begin{enumerate}
\item\label{item:ind-finite} On a finite interval $J=[t_0,t_1]$, assume that $\rho$ has positive lower and finite upper bounds, that $\rho,u$ are bounded in $W^{1,q},W^{1,6}$ respectively, and that $\rho-\rn,u,d,\nabla d$ have finite mixed norms through order $m$. Suppose that $\rho(t_0)\in C^{m+1,\theta}(\bar\Omega)$ for some $0<\theta<1$ and that the parabolic initial jets computed at $t_0$ have the regularity and wall compatibility required by Lemma~\ref{lem:wallreg} at the orders specified below. Then the four fields have finite mixed norms through order $m+1$ on $J$.
\item\label{item:ind-late} Under the hypotheses and bounds of Theorem~\ref{thm:second}(1), suppose the mixed derivatives of $\rho-\rn,u,d-d_\infty,\nabla d$ through order $m$ decay exponentially on every $I_n$ with $n\ge S$ for some integer $S\ge1$. If $\rho(s)\in C^{m+1,\theta}(\bar\Omega)$ at one finite time $s>S$, for some $0<\theta<1$, then the derivatives through order $m+1$ decay exponentially on every sufficiently late $I_n$. The prefactor may depend on $s$ and this trace norm.
\end{enumerate}
\end{lemma}

\begin{proof}
For a field in the induction hypothesis, its $j$th time derivative has parabolic order $m-j+\theta$ for $0\le j\le m$, after decreasing $\theta$. Indeed, $|\beta|+2i\le m-j$ implies $|\beta|+i+j\le m$, and when $|\beta|+2i=m-j-1$ the next time derivative is still available.

In part~\ref{item:ind-finite} use $d$ in the heat estimates. Write $d_j,z_j$ at $t_0$ for the formal initial values of the $j$th time derivatives. The initial terms in the scalar heat, slip and gradient heat estimates, respectively, are
\[
 \|d_j(t_0)\|_{C^{m-j+2,\theta}},\qquad
 \|z_j(t_0)\|_{C^{m-j+2,\theta}}\quad(0\le j\le m),\qquad
 \|\nabla d_m(t_0)\|_{C^{2,\theta}} .
\]
Their boundary conditions are those of Lemma~\ref{lem:wallreg}, including its compatibility conditions at $t_0$. Cover $J$ by finitely many overlapping time strips. The first uses these initial data. On subsequent strips trim the left endpoints within the overlaps and use the interior-in-time estimate. In part~\ref{item:ind-late} all the parabolic estimates are interior in time, and the left endpoints of the nested strips that reach $s$ can be chosen between $S$ and $s$.

Write $h=d$ in part~\ref{item:ind-finite} and $h=d-d_\infty$ in part~\ref{item:ind-late}. In both cases $h_t-\Delta h=g_d$ with homogeneous Neumann data. The table gives the order of the estimates. Each time derivative counts once in the mixed norms. We write $\theta'>0$ for the minimum of the finitely many H\"older exponents used at this step.
\begin{center}\small
\begin{tabular}{ll}
Quantity & Estimate obtained, $0\le j\le m$\\ \hline
$\partial_t^j V,\ \partial_t^j\nabla V,\ \partial_t^j V_t$
 & at least $m-j$ spatial derivatives and a positive time exponent\\
$\partial_t^j h,\ \partial_t^j z$ & parabolic order $m-j+2+\theta'$\\
$u,\ \nabla d$ & ordinary order $m+1$, including the pure time layer\\
$\rho-\rn$ & spatial order $m+1$ along the flow, then mixed order $m+1$
\end{tabular}\end{center}
The final spatial exponent $\alpha$ in Theorem~\ref{thm:second} is obtained from an extra integer derivative and is independent of this intermediate choice.

\paragraph{Director, then velocity.}
On an interval $J$ and a subinterval $J'$ shortened from the left, set $\beta_j=m-j+\theta$. Lemma~\ref{lem:wallreg} with scalar Neumann data gives
\[
 \|\partial_t^j h\|_{\beta_j+2;J'}
 \le C\big(\|\partial_t^jg_d\|_{\beta_j;J}
              +\|\partial_t^j h\|_{C^0(\bar\Omega\times J)}\big).
\]
On the first strip of part~\ref{item:ind-finite} take $J'=J$ and add $C\|d_j(t_0)\|_{C^{m-j+2,\theta}}$ on the right. Since $g_d$ satisfies the order-$m$ mixed derivative bounds, $\partial_t^j h$ gains parabolic order $m-j+2+\theta$ for each $j\le m$. After taking two spatial derivatives, $\nabla^2d$ satisfies the mixed bounds through order $m$, as does the elastic force $S_d$. By Lemma~\ref{potential} so does the forcing in \eqref{zeq}. Put $z_j=\partial_t^j z$ and $f_z=-V_t-u\cdot\nabla V-a_1S_d$. Lemmas~\ref{lem:wallreg} and~\ref{lem:diff} give successively for $0\le j\le m$, on nested intervals and with a common $\theta$ in $\beta_j$,
\begin{align*}
 \|z_j\|_{\beta_j+2;J'}\le {}&
 C\big(\|z_j\|_{C^0(\bar\Omega\times J)}+\|\partial_t^j f_z\|_{\beta_j;J}\big)\\
 &+C\sum_{i=1}^j\binom{j}{i}
 \big(\|\partial_t^i a_1\|_{\beta_j;J}\|\LL z_{j-i}\|_{\beta_j;J}
 +\|\partial_t^i u\|_{\beta_j;J}\|\nabla z_{j-i}\|_{\beta_j;J}\big).
\end{align*}
In each product, the coefficient has order at least $m-i+\theta\ge\beta_j$, and $\LL z_{j-i}$ has order $\beta_j+i$ from the earlier layer. The source is controlled by $S_d$ and Lemma~\ref{potential}. The induction hypothesis and Lemma~\ref{potential} bound $z_j=\partial_t^j(u-V)$ in $C^0$. On a compact interval these estimates are finite by Lemma~\ref{potential} and the initial terms above. On a late strip $J'\subset[n-1,n+2]$ they give
\[
 \|\partial_t^j D_x^2 z\|_{\beta_j;J'}
 +\|\partial_t^j\nabla u\|_{\beta_j;J'}
 \le C\big(\|z_j\|_{\beta_j+2;J'}+\|\partial_t^j\nabla V\|_{\beta_j;J'}\big)
 \le Ce^{-cn}.
\]
The remaining velocity derivative is $\partial_t^{m+1}u=\partial_t z_m+\partial_t^m V_t$. The two terms are controlled by the last Schauder estimate and Lemma~\ref{potential}, respectively.

\paragraph{Pure time derivative of the director gradient.}
The scalar heat estimate gives $\nabla^2d$ through mixed order $m$. The outstanding derivative of $\nabla d$ is $\nabla\partial_t^{m+1}d$. By \eqref{deq},
\[
 \partial_i g_d=-(\partial_i u)\cdot\nabla d-u\cdot\nabla\partial_i d
       +2(\nabla d:\nabla\partial_i d)d+|\nabla d|^2\partial_i d .
\]
Each product is controlled through order $m$ by the bounds for $\nabla u$, $\nabla^2d$ and the induction hypothesis. For each component $d^a$ put $w=\nabla\partial_t^m d^a$. Differentiation in distributions gives
\[
 w_t-\Delta w=\partial_t^m\nabla g_d^a,\qquad
 w\cdot n=\partial_n\partial_t^m d^a=0,\qquad (\cu w)\times n=0.
\]
The scalar estimate supplies the spatial $C^{1,\theta}$ trace of $w$, and $w$ is a gradient. Thus Lemma~\ref{lem:wallreg} for the vector heat equation gives on a smaller late strip $J''$
\[
 \|\partial_t w\|_{\theta;J''}
 \le C\big(\|w\|_{C^0(\bar\Omega\times J')}
           +\|\partial_t^m\nabla g_d^a\|_{\theta;J'}\big)
 \le Ce^{-cn}.
\]
On the first strip in part~\ref{item:ind-finite}, the up-to-initial-time estimate adds $C\|\nabla d_m(t_0)\|_{C^{2,\theta}}$ and gives a finite bound there. These estimates control the pure time derivative up to the wall.

\paragraph{The first time derivative of the pressure equation.}
For $m=1$ the pure time term is
\[
 \nu V_{tt}=-\mathcal T\dv(P_tu+Pu_t)
  -(\gamma-1)\{\mathcal T (P_t\dv u)+\mathcal T (P\dv u_t)\}.
\]
Replace the last $\mathcal T (P\dv u_t)$ by $\mathcal T\dv(Pu_t)-\mathcal T(u_t\cdot\nabla P)$. Then $z$ has parabolic order $3+\theta'$ and $z_t$ has order $2+\theta'$; the boundary trace of $\nabla z_t$ already comes from the first estimate. In particular $D_x^2\dv z$ is available before the evolution equation for $D_x^2\rho$ is differentiated. This order of the estimates also applies at general $m$.

\paragraph{Spatial derivatives of the density.}
Put $l=m+1$. The parabolic bounds for $\nabla u$ and $D_x^2 z$ control $u,\dv z$ in spatial $C^{l,\theta'}$. These bounds hold from $t_0$ in part~\ref{item:ind-finite} and from $s$ in part~\ref{item:ind-late}. The density equation along the flow takes the form
\[
 \frac{d}{dt}\rho(t,X)=-f(\rho(t,X))-\rho(t,X)\big((\dv z)(t,X)-\av p(t)/\nu\big).
\]
The initial value is $\rho(t_0,x)$ or $\rho(s,x)$, respectively. The flow $X$ and $(\dv z)\circ X$ are $C^{l,\theta'}$ in the initial position, and $f$ is smooth on the positive density range. Differentiable dependence for the scalar equation propagates the given trace on finite intervals, taking $\theta'$ no larger than its exponent. Write $R_l=D_x^l\rho$ and let $e_i$ denote the $i$th coordinate multi-index. For $|\beta|=l$ collect in $(\mathcal C_l)_\beta$ all terms involving at most $l-1$ density derivatives. Differentiating \eqref{req} gives
\begin{equation}\label{toptransport}
\begin{aligned}
 D_t D_x^\beta\rho+b_0D_x^\beta\rho
 &=\big(b_0-f'(\rho)-\dv z+\av p/\nu\big)D_x^\beta\rho\\
 &\quad-\sum_{i:\,\beta_i>0}\beta_i(\partial_i u)\cdot\nabla D_x^{\beta-e_i}\rho
       +(\mathcal C_l)_\beta .
\end{aligned}
\end{equation}
The displayed sum contains the order-$l$ terms from the transport commutator. Its lower-order terms and the remainder $D_x^\beta f(\rho)-f'(\rho)D_x^\beta\rho$ enter $\mathcal C_l$. The forcing $(\mathcal C_l)_\beta$ includes $-\rho D_x^\beta\dv z$, already controlled by the parabolic estimate. Thus $\mathcal C_l$ is bounded in spatial $C^{\theta'}$ on $J$ in part~\ref{item:ind-finite} and its norm decays exponentially in part~\ref{item:ind-late}.

In particular, the product with $\dv z$ contributes
\[
 -D^\beta(\rho\dv z)
 =-\rho D^\beta\dv z-(\dv z)D^\beta\rho
   -\sum_{0<\alpha<\beta}\binom{\beta}{\alpha}
          D^\alpha\rho\,D^{\beta-\alpha}\dv z ,
\]
where the sum uses componentwise subindices different from $0$ and $\beta$. The parabolic estimate controls the first term. The coefficient $\dv z$ in the second is bounded on $J$ in part~\ref{item:ind-finite} and decays in part~\ref{item:ind-late}.

\emph{Finite interval.} Put $X(t)=X(t;t_0,\cdot)$. Since $\int_J\|\nabla u\|_\infty\,dt<\infty$, both $X(t)$ and $X(t)^{-1}$ are uniformly Lipschitz on $J$. Composing \eqref{toptransport} with $X(t)$ gives a linear equation for $R_l(t)\circ X(t)$ with bounded $C^{\theta'}$ coefficients. The product inequality in $C^{\theta'}$ and finite-time Gronwall give
\begin{equation*}\tag{\ref*{toptransport}a}\label{eq:finite-density-trace}
 \sup_{t\in J}\|D_x^l\rho(t)\|_{C^{\theta'}}
 \le C_{J,m}\left(\|D_x^l\rho(t_0)\|_{C^{\theta'}}
               +\int_{t_0}^{t_1}\|\mathcal C_l(r)\|_{C^{\theta'}}\,dr\right).
\end{equation*}
Here $C_{J,m}$ depends on the interval, the flow bounds and the coefficient bounds obtained before differentiating the density. Equation~\eqref{toptransport} now bounds $D_tR_l$ in $L^\infty(J\times\Omega)$. Integration along a path and the spatial H\"older estimate give a finite time seminorm since the displacement from $r$ to $t$ is at most $|t-r|\sup_J\|u\|_\infty$. The continuity equation below then gives the mixed derivatives in part~\ref{item:ind-finite}.

\emph{Late time.} The interior-in-time estimates for $u,\dv z$ reach back to $s$ and hold on every $[s,T]$. Thus the transport estimate \eqref{eq:finite-density-trace} applies there with initial term $\|D_x^l\rho(s)\|_{C^{\theta'}}$ and gives a finite norm at every finite $T\ge s$. For the damping estimate take such a $T$ and use $X=X(t;T,\cdot)$. Tangency gives $X(\Omega)=\Omega$ and $\partial_t\det D_xX=((\dv u)\circ X)\det D_xX$. Differentiating the integral in flow coordinates gives
\[
 \tfrac12\frac{d}{dt}\|R_l\|_2^2
 =\int_\Omega\left(R_l\cdot D_t R_l+\tfrac12(\dv u)|R_l|^2\right)dx .
\]
Here $D_tR_l$ is given along trajectories by \eqref{toptransport}, so this test uses only $l$ spatial derivatives of $\rho$.
On ordered derivative tensors the sum of the terms involving $\partial_i u$ has operator norm at most $l\|\nabla u\|_\infty$, by applying $\nabla u$ in each derivative slot. Choose $T$ so that for $t\ge T$
\[
 \|b_0-f'(\rho)-\dv z+\av p/\nu\|_\infty
    +l\|\nabla u\|_\infty+\tfrac12\|\dv u\|_\infty\le b_0/4 .
\]
Young's inequality absorbs the forcing at a further cost of $b_0\|R_l\|_2^2/4$. This gives
\[
 \tfrac12\frac{d}{dt}\|R_l\|_2^2
     +\tfrac{b_0}{2}\|R_l\|_2^2\le b_0^{-1}\|\mathcal C_l\|_2^2 .
\]
This controls the top derivative in $L^2$. To control its spatial H\"older seminorm we use the same damped equation along pairs of trajectories.

For this $T$, write $X(t,x)=X(t;T,x)$ and put $U(t,x)=R_l(t,X(t,x))$. The late-time flow satisfies
\[
 \max\{\mathrm{Lip}\,X(t),\mathrm{Lip}(X(t)^{-1})\}
 \le C\exp\!\left(C\int_T^t\|u(s)\|_{C^1}\,ds\right).
\]
The exponential $C^1$ decay of $u$ bounds this uniformly in $t$. A bounded $C^1$ extension and tangency give the same estimate in the Euclidean metric on the smooth domain. Composition with $X$ is thus bounded on $C^{\theta'}$. In particular, after composition both $b_0-f'(\rho)-\dv z+\av p/\nu$ and $\nabla u$ have $C^{\theta'}$ norm at most $Ce^{-ct}$. Applying the H\"older product estimate to \eqref{toptransport} along the flow gives
\[
\begin{aligned}
 \|U(t)\|_{C^{\theta'}}&\le e^{-b_0(t-T)}\|U(T)\|_{C^{\theta'}}
 +\int_T^t e^{-b_0(t-s)}
 \left(Ce^{-cs}\|U(s)\|_{C^{\theta'}}+
       \|\mathcal C_l(s)\circ X(s)\|_{C^{\theta'}}\right)ds .
\end{aligned}
\]
The integral inequality in Lemma~\ref{pre:gron} bounds the propagator by
$C\exp(-b_0(t-s)+C\int_s^t e^{-c\tau}\,d\tau)$.
For $0<c'<\min\{b_0,c\}$ the convolution of $e^{-b_0(t-s)}$ with $e^{-cs}$ is bounded by $C_T e^{-c'(t-T)}$. Composing $U$ with the inverse flow therefore gives exponential decay of $\|R_l(t)\|_{C^{\theta'}}$. To recover the time seminorm at fixed spatial points, put $X_{t,s}=X(t;s,\cdot)$ for $s\le t$ in $I_n$. By \eqref{toptransport} along the flow,
\begin{align*}
 \|R_l(t)-R_l(s)\|_\infty
 &\le \|R_l(t)\circ X_{t,s}-R_l(s)\|_\infty
       +[R_l(t)]_{\theta'}\|X_{t,s}-\mathrm{id}\|_\infty^{\theta'}\\
 &\le Ce^{-c'n}\big(|t-s|+|t-s|^{\theta'}\big).
\end{align*}
The second term uses $\|X_{t,s}-\mathrm{id}\|_\infty\le |t-s|\sup_{I_n}\|u\|_\infty$. This proves the required parabolic time bound on unit intervals.

For both parts, recover the mixed derivatives from the continuity equation. For $1\le j\le m+1$ and $|\beta|=m+1-j$, it gives
\[
 D_x^\beta\partial_t^j\rho
 =-\sum_{\alpha\le\beta}\sum_{i=0}^{j-1}
   \binom{\beta}{\alpha}\binom{j-1}{i}
   \dv\!\left[(D_x^\alpha\partial_t^i\rho)
              (D_x^{\beta-\alpha}\partial_t^{j-1-i}u)\right].
\]
A density derivative of order $m+1$ occurs only when $(\alpha,i)=(\beta,j-1)$ and the divergence differentiates $\rho$. Its time index is $j-1$. Starting with the spatial estimate and increasing $j$ therefore gives all mixed derivatives up to $\partial_t^{m+1}\rho$. The factors are bounded in part~\ref{item:ind-finite}, and each product contains a decaying velocity factor in part~\ref{item:ind-late}.
\end{proof}

\subsection{Initial traces and the common decay rate}\label{sec:traces}

\begin{proposition}[Regularity on compact time intervals]\label{prop:compact}
Suppose a positive-density strong solution exists on $[0,T_f]$ with smooth compatible data and smooth boundary, and $\inf_{\bar\Omega\times[0,T_f]}\rho>0$. For each finite $m$ its mixed derivatives of $(\rho-\rn,u,d,\nabla d)$ through ordinary order $m$ have finite $C^{\theta_m,\theta_m/2}$ norms there for some $\theta_m>0$.
\end{proposition}
\begin{proof}
The initial jets are formal quantities determined by the data. Starting with $\rho_0,u_0,d_0$, expand each right-hand side by the product and chain rules and insert the values already computed through order $j$.
\begin{align*}
 \rho_{j+1}^0&=-\dv(\partial_t^j(\rho u))^0,\\
 u_{j+1}^0&=\big[\partial_t^j\{\rho^{-1}(\LL u-\nabla P-S_d)-u\cdot\nabla u\}\big]^0,\\
 d_{j+1}^0&=\big[\partial_t^j\{\Delta d-u\cdot\nabla d+|\nabla d|^2d\}\big]^0,
\end{align*}
where $(S_d)_i=\partial_i d\cdot\Delta d$. The director-gradient datum is $\nabla d_j^0$, and the corrected velocity datum is $z_j^0=u_j^0-\nu^{-1}\mathcal T p_j^0$. The Neumann inverse gives zero normal trace and zero curl for $\mathcal T p_j^0$. The prescribed compatibility of $u_j^0,d_j^0$ therefore gives the corresponding slip and Neumann traces for $z_j^0,d_j^0$ and the vector heat traces for each component gradient $\nabla d_j^0$.

Since $\inf\rho_0>0$, the first velocity jet gives the compatibility datum
\[
 g_0=\frac{\LL u_0-\nabla P(\rho_0)-\nabla d_0\cdot\Delta d_0}{\sqrt{\rho_0}}
     =\sqrt{\rho_0}\,(u_1^0+u_0\cdot\nabla u_0)\in L^2(\Omega).
\]
Together with \eqref{eq:bc}, this verifies the hypotheses of the local theorem of Huang, Wang and Wen~\cite[Definition~1.1, Theorem~1.2 and (1.9)--(1.10), pp.~2224--2225]{HWW}. Take their solution on $J=[0,T_0]$ with $T_0$ small enough that $\rho\ge\tfrac12\min_{\bar\Omega}\rho_0$, or the given solution on $J=[\tau,T_f]$ with $0<\tau<T_f$. Both have $\rho\in L^\infty(J;W^{1,q})$, $u,\nabla d\in L^\infty(J;H^2)$ and $\sqrt\rho\,u_t\in L^\infty(J;L^2)$. The embedding $H^2\hookrightarrow W^{1,6}$ supplies the velocity bound in Lemma~\ref{potential}. Equation~\eqref{eq:model} gives
\begin{align*}
 \|\rho_t\|_2 &\le \|u\|_\infty\|\nabla\rho\|_2+\|\rho\|_\infty\|\dv u\|_2,
 & \|u_t\|_2 &\le \|\rho^{-1/2}\|_\infty\|\sqrt\rho\,u_t\|_2,\\
 \|d_t\|_{H^1} &\le \|\Delta d\|_{H^1}+\|u\cdot\nabla d\|_{H^1}
              +\big\||\nabla d|^2d\big\|_{H^1}.
\end{align*}
Thus for each component $f$ of $(\rho-\rn,u,d,\nabla d)$, $\|\partial_t f\|_{L^\infty(J;L^2)}\le C_J$.
Set $\beta=1-3/q$. Morrey's inequality gives $\sup_{t\in J}\|f(t)\|_{C^\beta}\le C_J$, and Lemma~\ref{pre:interp} gives
\[
 \|f(t)-f(s)\|_\infty
 \le C_J\|f(t)-f(s)\|_2^{\beta/(\beta+3/2)}
 \le C_J|t-s|^{\beta/(\beta+3/2)},\qquad s,t\in J.
\]
Here $\beta/(\beta+3/2)\ge\beta/2$ since $3<q<6$. This gives the order-zero $C^{\beta,\beta/2}$ bound on either interval.

On the Huang--Wang--Wen solution apply Lemma~\ref{lem:ind}(\ref{item:ind-finite}) with $t_0=0$ for $m=0,1,2$. At each step its density datum is $D_x^{m+1}\rho_0$, and its parabolic initial data are the smooth compatible jets above. In particular $u\in L^\infty(0,T_0;C^3)\subset L^2(0,T_0;W^{3,q})$. This supplies the remaining regularity in the uniqueness class of Liu and Zhong~\cite[(12) and Lemma~2.1, pp.~2161--2162]{LZ}. Their local uniqueness identifies the two solutions on an interval containing zero.

Choose $\tau>0$ inside this interval of agreement with $\tau<T_f$. The order-zero estimates on $[0,\tau]$ and $[\tau,T_f]$ give the given solution the order-zero bound on all of $[0,T_f]$, together with the finite $W^{1,q}$ and $W^{1,6}$ bounds for $\rho$ and $u$. Now keep $t_0=0$ and $t_1=T_f$ at every step of Lemma~\ref{lem:ind}(\ref{item:ind-finite}). In \eqref{eq:finite-density-trace} with $l=m+1$ the initial term is
\[
 \|D_x^{m+1}\rho_0\|_{C^{\theta'}}<\infty .
\]
Smoothness of $\rho_0$ provides this term for each $m$, and the jets at zero provide the parabolic traces. Starting at $m=0$ gives, for every finite $m$ and some $\theta_m>0$,
\[
 \max_{|\alpha|+j\le m}
 \|D_x^\alpha\partial_t^j f\|_{C^{\theta_m,\theta_m/2}(\bar\Omega\times[0,T_f])}
 \le C_{m,T_f}.
\]
The constant may depend on $T_f$, the density lower bound, the strong-solution norms and finitely many initial norms.
\end{proof}

\begin{proof}[Proof of Theorem~\ref{thm:second}(2)]
Part (1) and the time interpolation in Section~\ref{sec:potential-setup} give decay at order zero. Choose an integer $S_m\ge1$ such that order-$m$ decay holds on every $I_n$ with $n\ge S_m$. Set $s=S_m+2$. The smooth compatible initial data and the positive lower density bound from part (1) allow us to apply Proposition~\ref{prop:compact} on $[0,s]$ at order $m+1$. In particular,
\[
 \|D_x^{m+1}\rho(s)\|_{C^{\theta_{m+1}}}\le C_{m+1,s}<\infty .
\]
Use this trace and the order-$m$ decay in Lemma~\ref{lem:ind}(\ref{item:ind-late}) to obtain decay at order $m+1$. The trace contributes to the prefactor through the initial term in the damped transport estimate. A single finite $s$ at each step suffices.

\paragraph{One rate for all finite orders.}
Set $\mathbf U=(\rho-\rn,u,d-d_\infty,\nabla d)$. By \eqref{rboot} and Sobolev embedding there is $c_b>0$ with $\|\mathbf U(t)\|_\infty\le Ce^{-c_bt}$ for $t\ge1$. Proposition~\ref{prop:compact} bounds $\mathbf U$ on $[0,1]$, so the same estimate holds for $t\ge0$ after enlarging $C$. The preceding induction and the compact-time argument give $K_L=\sup_{t\ge0}\|\mathbf U(t)\|_{C^L}<\infty$ for each integer $L$. Fix $j=k+1$ and $L=2j$. The second estimate in Lemma~\ref{pre:interp} gives
\begin{equation}\label{eq:common-rate}
 \|\mathbf U(t)\|_{C^j}\le C_j\big(\|\mathbf U(t)\|_\infty^{1/2}K_{2j}^{1/2}
                      +\|\mathbf U(t)\|_\infty\big)\le C'_j e^{-c_bt/2}.
\end{equation}
The exponent in~\cite[Theorem~1.2]{LWZ} decreases with the order. Here the higher-order bound enters through the prefactor $K_{2j}$. Since $j=k+1$ and $\mathbf U$ contains both $d-d_\infty$ and $\nabla d$, embedding $C^{k+1}$ in $C^{k,\alpha}$ gives
\[
 \|\rho-\rn\|_{C^{k,\alpha}}+\|u\|_{C^{k,\alpha}}
 +\|d-d_\infty\|_{C^{k+1,\alpha}}
 \le C_{k,\alpha}\|\mathbf U\|_{C^{k+1}}\le C'_{k,\alpha}e^{-c_bt/2}.
\]
Thus $\eta_*=c_b/2$ works for every finite $k$ and $0<\alpha<1$ in \eqref{target}.
\end{proof}

\paragraph{Data availability}
No datasets were used in this study.

\paragraph{Conflict of interest}
The author declares no conflict of interest.

\section*{Acknowledgment}
The author used generative AI tools to develop and check mathematical arguments and to draft and revise the manuscript.

\appendix
\section{The initial hemisphere condition}\label{app:hemisphere}
Lei, Li and Zhang~\cite{LeiLiZhang} proved a hemisphere estimate on $\mathbb R^2$. Liu, Wu and Zhong~\cite[Remark~1.2, p.~112]{LWZ} treated the periodic case. The following estimate includes the curvature term for a three-dimensional Neumann domain.

\begin{lemma}\label{lem:hemisphere}
Let $d\in H^3(\Omega;\mathbb S^2)$ with $\partial_n d=0$. Suppose that $d(x)\cdot e\ge\kappa>0$ throughout $\Omega$ for a fixed $e\in\mathbb S^2$. Then
\[
 \|\nabla d\|_2^2+\|\nabla d\|_4^4
 \le C_{\Omega,\kappa}\|\Delta d+|\nabla d|^2d\|_2^2 .
\]
\end{lemma}
\begin{proof}
Write $\tau(d)=\Delta d+|\nabla d|^2d$, $h=d\cdot e$ and $w=d/h$. Then $\partial_n w=0$ and $\dv(h^2\nabla w)=h\tau(d)-d(e\cdot\tau(d))$. The zero normal flux permits the test $w-\av w$. Since $h\ge\kappa$, Poincar\'e's inequality gives
\[
 \kappa^2\|\nabla w\|_2^2
 \le -\int_\Omega(w-\av w)\cdot\big[h\tau(d)-d(e\cdot\tau(d))\big]\,dx
 \le 2C_\Omega\|\nabla w\|_2\|\tau(d)\|_2 .
\]
As $d=w/|w|$ and $|w|\ge1$, this also bounds $\|\nabla d\|_2$.

Set $f=|\nabla d|$. Testing $-\Delta h=f^2h-e\cdot\tau(d)$ with $f^2/h$ has zero boundary term because $\partial_n h=0$. The inequality $2(f/h)\nabla h\cdot\nabla f-(f/h)^2|\nabla h|^2\le|\nabla f|^2$ gives
\[
 \|f\|_4^4\le \|\nabla f\|_2^2+\kappa^{-1}\|\tau(d)\|_2\|f\|_4^2 .
\]
In differentiating $f$, only the tangential part of $\partial_{ij}d$ contributes, since $\partial_jd\perp d$. Its normal component is $-(\partial_i d\cdot\partial_j d)d$. Cauchy--Schwarz therefore gives, almost everywhere,
\[
 |\nabla f|^2\le|\nabla^2d|^2-\sum_{i,j}(\partial_i d\cdot\partial_j d)^2
 \le|\nabla^2d|^2-\tfrac12 f^4 .
\]
For the last inequality the Gram matrix $(\partial_i d\cdot\partial_j d)_{ij}$ has trace $f^2$ and rank at most two, since each $\partial_i d$ lies in $T_d\mathbb S^2$.

For a scalar component $g$ of $d$, the divergence identity and the tangential derivative of $\partial_n g=0$ read
\[
 \begin{aligned}
 \dv\big(D^2g\,\nabla g-(\Delta g)\nabla g\big)&=|D^2g|^2-(\Delta g)^2,\\
 D^2g(n,X)&=-\partial_Xn\cdot\nabla_{\tan}g
       \qquad (X\text{ tangent to }\partial\Omega).
 \end{aligned}
\]
Thus with $\mathrm{II}(X,Y)=\partial_Xn\cdot Y$ one gets
\[
 \|D^2 g\|_2^2=\|\Delta g\|_2^2
 -\int_{\partial\Omega}\mathrm{II}(\nabla_{\tan}g,\nabla_{\tan}g)\,dS .
\]
Bounded curvature and the trace inequality bound the absolute value of the boundary integral by $\tfrac15\|\nabla^2g\|_2^2+C_\Omega\|\nabla g\|_2^2$. Summing over components gives $\|\nabla^2d\|_2^2\le\tfrac54\|\Delta d\|_2^2+C_\Omega\|\nabla d\|_2^2$. By \eqref{eq:tension-split}, $\|\Delta d\|_2^2=\|\tau(d)\|_2^2+\|f\|_4^4$. Combining the estimates yields
\[
 \tfrac14\|f\|_4^4
 \le C_\Omega\bigl(\|\tau(d)\|_2^2+\|\nabla d\|_2^2\bigr)
       +\kappa^{-1}\|\tau(d)\|_2\|f\|_4^2 .
\]
Young's inequality absorbs $\tfrac18\|f\|_4^4$ on the left. The estimate for $\|\nabla d\|_2$ from the first paragraph completes the proof.
\end{proof}

\paragraph{The initial trace in Remark~\ref{rem:initial-hemisphere}.}
For the coupled flow, Liu and Zhong~\cite[Lemma~2.1, (33), (109), pp.~2162, 2165, 2189]{LZ} bound $\|\nabla u\|_2^2+\|\Delta d\|_2^2$ on an initial interval in the local existence argument preceding (110). This initial bound uses the $H^1$ velocity and $H^2$ director traces. Local uniqueness gives $\sup_{0<t\le T_*}\|\Delta d(t)\|_2<\infty$ for the given solution on the same interval. The Neumann estimate bounds $\|d(t)\|_{H^2}$. The prescribed $L^2$ trace and $H^{7/4}(\Omega)\hookrightarrow C(\bar\Omega)$ give
\[
 \|d(t)-d_0\|_\infty
 \le C\|d(t)-d_0\|_2^{1/8}
       \big(\|d(t)\|_{H^2}+\|d_0\|_{H^2}\big)^{7/8}
 \longrightarrow0 \qquad(t\downarrow0).
\]

For the pure heat flow, let $d$ have its prescribed $L^2$ initial trace and satisfy the Dirichlet energy inequality from time zero. The local Neumann solution $v$ from the same $H^2$ data belongs to $C([0,T_*];H^2)$. Indeed, $z\mapsto|\nabla z|^2z$ is locally Lipschitz from $H^2$ to $H^{1/4}$, and the Neumann heat semigroup has $H^{1/4}$ to $H^2$ norm at most $Ct^{-7/8}$ for $0<t\le1$. The Duhamel formula is therefore a contraction for small $T_*$. Testing the equation for $|v|^2-1$ with that function gives $|v|=1$, since its initial data vanish and its potential $2|\nabla v|^2$ is bounded in $L^3$.

Write $g=v_t=\Delta v+|\nabla v|^2v\in C([0,T_*];L^2)$. Since $g\cdot v=0$, the differentiated equation gives $(\partial_t-\Delta)|g|\le|\nabla v|^2|g|$ with Neumann data, by regularization of the norm. The heat semigroup has $L^2$ to $L^\infty$ norm at most $Ct^{-7/8}$ by the $H^{7/4}$ embedding. Integrating its comparison formula from $\delta>0$ gives, for $0<\delta<T\le\min(1,T_*)$,
\[
 \int_\delta^T\|g\|_\infty\,dt
 \le C T^{1/8}\left(\|g(\delta)\|_2+
       \sup_{[0,T]}\|\nabla v\|_4^2\int_\delta^T\|g\|_\infty\,dt\right).
\]
Take $T$ small enough to absorb the last term and let $\delta\downarrow0$. Then $g\in L^1(0,T;L^\infty)$.

With $w=d-v$, subtraction and testing by $w_t$ give
\[
 \tfrac12\tfrac d{dt}\|\nabla w\|_2^2+\|w_t\|_2^2
 =\int_\Omega\bigl[|\nabla v|^2w\cdot w_t
 -(2\nabla v:\nabla w+|\nabla w|^2)w\cdot g\bigr]\,dx .
\]
The boundary term vanishes by $\partial_n w=0$. Using $|w|\le2$ and $H^1\hookrightarrow L^6$ gives
\begin{align*}
 \left|\int_\Omega|\nabla v|^2w\cdot w_t\,dx\right|
 &\le \tfrac14\|w_t\|_2^2+C\|\nabla v\|_6^4\|w\|_{H^1}^2,\\
 \left|\int_\Omega(2\nabla v:\nabla w+|\nabla w|^2)w\cdot g\,dx\right|
 &\le 2\|g\|_\infty\big(\|\nabla v\|_6\|\nabla w\|_2\|w\|_3
                              +\|\nabla w\|_2^2\big).
\end{align*}
Adding $\tfrac12(\|w\|_2^2)'\le\tfrac14\|w_t\|_2^2+\|w\|_2^2$ gives
\[
 \frac{d}{dt}\|w\|_{H^1}^2\le C(1+\|g\|_\infty)\|w\|_{H^1}^2 ,
 \qquad g\in L^1(0,T;L^\infty).
\]
The $L^2$ initial trace gives weak $H^1$ convergence of $d(t)$ to $d_0$. The energy bound $\|\nabla d(t)\|_2\le\|\nabla d_0\|_2$ makes it strong. Gronwall's inequality from $\delta>0$, followed by $\delta\downarrow0$, shows that $d=v$ on $(0,T]$. Thus $d$ also attains $d_0$ uniformly.

\end{document}